\documentclass[11pt,a4paper]{article}
\usepackage[T1]{fontenc}
\usepackage[utf8]{inputenc}
\usepackage{lmodern}
\usepackage{microtype}
\usepackage{amsmath,amssymb,amsthm,mathtools}
\usepackage[a4paper,margin=27mm,top=25mm,bottom=27mm]{geometry}
\usepackage[shortlabels]{enumitem}
\usepackage{xcolor}
\usepackage{tikz}
\usepackage{caption}
\definecolor{ink}{HTML}{1E3A4C}
\definecolor{accent}{HTML}{0E6B6B}
\definecolor{pale}{HTML}{DCEEEC}
\definecolor{sand}{HTML}{F7E5D7}
\definecolor{mist}{HTML}{E9EEF5}
\definecolor{growfill}{HTML}{D5EFEB}
\definecolor{growink}{HTML}{09615D}
\definecolor{singlefill}{HTML}{FBE5C6}
\definecolor{singleink}{HTML}{8B4619}
\definecolor{edgefill}{HTML}{DBE7F7}
\definecolor{edgeink}{HTML}{214F88}
\definecolor{lineink}{HTML}{78458F}
\definecolor{uniffill}{HTML}{EFEDF6}
\definecolor{unifink}{HTML}{524677}
\definecolor{geofill}{HTML}{EFF3F6}

\usepackage[bookmarksdepth=2,colorlinks=true,linkcolor=ink,citecolor=accent,urlcolor=accent,
  pdftitle={The Weisfeiler-Leman dimension of strongly regular graphs}]{hyperref}

\newtheorem{theorem}{Theorem}[section]
\newtheorem{proposition}[theorem]{Proposition}
\newtheorem{lemma}[theorem]{Lemma}
\newtheorem{corollary}[theorem]{Corollary}

\theoremstyle{definition}
\newtheorem{definition}[theorem]{Definition}
\newtheorem{remark}[theorem]{Remark}

\newcommand{\WLdim}{\dim_{\mathrm{WL}}}
\newcommand{\WL}[1]{#1\text{-}\mathsf{WL}}
\newcommand{\Cnt}[1]{\mathsf{C}^{#1}}
\newcommand{\E}{\mathbb{E}}
\newcommand{\one}{\mathbf{1}}
\newcommand{\F}{\mathbb{F}_2}
\newcommand{\LS}{\mathrm{LS}}
\newcommand{\eps}{\varepsilon}

\newcommand{\dset}{\mathcal{D}}
\newcommand{\eset}{\mathcal{E}}
\DeclareMathOperator{\tr}{tr}
\DeclareMathOperator{\rk}{rank}
\DeclareMathOperator{\im}{im}
\DeclareMathOperator{\Hom}{Hom}
\DeclareMathOperator{\Aut}{Aut}

\setlist{topsep=3pt,itemsep=2pt,parsep=0pt}
\numberwithin{equation}{section}
\allowdisplaybreaks[2]
\title{The Weisfeiler--Leman dimension of strongly regular graphs}
\author{Tomáš Novotný\\[0.4em]
  \small Logic and Theory of Discrete Systems, Faculty of Computer Science \\
  \small RWTH Aachen University, Germany\\
  \small\texttt{novotny@lics.rwth-aachen.de}}
\date{\today}

\begin{document}
\maketitle
\vspace{-2.2em}

\begin{center}
\textit{This is a preliminary version. See Section~\ref{sec:independent} for details.}
\end{center}

\begin{abstract}
We show that the Weisfeiler--Leman dimension of strongly regular graphs of order $n$ is $\Theta(\log n)$. Every strongly regular graph of order $n$ is identified by the $O(\log n)$-dimensional Weisfeiler--Leman algorithm, and for infinitely many $n$ there are non-isomorphic strongly regular graphs of order $n$ that the $k$-dimensional algorithm cannot distinguish for some $k=\Omega(\log n)$.

For the upper bound we prove that every primitive strongly regular graph, apart from the triangular graphs, the square lattice graphs and their complements, has a set of $O(\log n)$ vertices whose individualisation, followed by colour refinement, produces a discrete colouring. In particular, these graphs have bases of logarithmic size and automorphism groups of order $n^{O(\log n)}$, as conjectured by Babai. The lower bound is attained by the Latin square graphs of two groups of nilpotency class two that are separated by a trace identity. Symmetric dimension expanders over $\mathbb F_2$ allow Duplicator to maintain a local group isomorphism throughout the bijective pebble game.
\end{abstract}


\section{Introduction}\label{sec:intro}

The Weisfeiler--Leman algorithm is the most widely used combinatorial approach to the graph isomorphism problem. Its $k$-dimensional version, $\WL{k}$, iteratively refines a colouring of the $k$-tuples of vertices of a graph: in each round, the new colour of a tuple records its old colour together with the colours of all tuples obtained by exchanging one entry. The power of the algorithm has an exact logical and combinatorial description. Cai, F\"urer and Immerman~\cite{CFI92} and Immerman and Lander~\cite{IL90} showed that $\WL{k}$ distinguishes two graphs if and only if some sentence of first-order logic with counting quantifiers and $k+1$ variables does, and Hella~\cite{Hel96} showed that this is the case if and only if Spoiler wins the bijective $(k+1)$-pebble game. The \emph{Weisfeiler--Leman dimension} $\WLdim(G)$ of a graph $G$ is the least $k$ such that $\WL{k}$ distinguishes $G$ from every graph not isomorphic to $G$. It measures the descriptive complexity of $G$ \cite{Gro17}: a graph of bounded Weisfeiler--Leman dimension can be identified in polynomial time, by a few rounds of a simple and canonical procedure.

Cai, F\"urer and Immerman~\cite{CFI92} constructed graphs of order $n$ with Weisfeiler--Leman dimension $\Omega(n)$. On the other hand, many natural classes have bounded dimension; for example, all classes excluding a fixed graph as a minor~\cite{Gro17}. In this paper we determine the Weisfeiler--Leman dimension of the class that has served as a benchmark for isomorphism testing for more than four decades: the class of strongly regular graphs.

A graph $G$ is \emph{strongly regular} with parameters $(n,d,\lambda,\mu)$ if it has $n$ vertices and is $d$-regular, any two adjacent vertices have exactly $\lambda$ common neighbours, and any two distinct non-adjacent vertices have exactly $\mu$ common neighbours. These are precisely the data that $\WL{2}$ can see: two strongly regular graphs with the same parameters are never distinguished by $\WL{2}$, and there are super-polynomially many pairwise non-isomorphic strongly regular graphs with the same parameters (see, for example,~\cite{CGGP23}). Accordingly, strongly regular graphs have been a central test case for isomorphism algorithms. Babai~\cite{Bab80} gave an algorithm of running time $n^{O(\sqrt n\log n)}$, which was improved to $\exp(\tilde O(n^{1/3}))$ by Spielman~\cite{Spi96} and to $\exp(\tilde O(n^{1/5}))$ by Babai, Chen, Sun, Teng and Wilmes~\cite{BCSTW13}. These bounds were overtaken only by Babai's quasipolynomial-time algorithm for general graphs~\cite{Bab16}. All these algorithms are based on individualisation and refinement, and their analysis rests on the structure of strongly regular graphs. Closely related is the question of how large the automorphism group of a strongly regular graph can be; we come back to this below.

\subsection{Results}

Our first theorem shows that strongly regular graphs have logarithmic Weisfeiler--Leman dimension.

\begin{theorem}\label{thm:upper}
There is an absolute constant $C$ such that every strongly regular graph $G$ of order $n\ge2$ satisfies $\WLdim(G)\le C\log n$.
\end{theorem}

Our second theorem shows that this is optimal up to the constant factor.

\begin{theorem}\label{thm:lower}
For every integer $k\ge1$ there are two non-isomorphic strongly regular graphs with parameters $(q^2,3(q-1),q,6)$, where $q=2^{4624(k+1)+17}$, that are not distinguished by $\WL{k}$. Both are Latin square graphs of groups of order $q$ and nilpotency class two. In particular, their order $n=q^2$ satisfies
\[
 \WLdim(G)\ \ge\ \frac{\log_2 n-34}{9248}.
\]
\end{theorem}

Together, the two theorems show that the maximum Weisfeiler--Leman dimension of a strongly regular graph of order $n$ is $O(\log n)$ for all $n$ and $\Omega(\log n)$ for infinitely many $n$.

Theorem~\ref{thm:upper} is proved by individualisation and refinement, and the proof yields more. A strongly regular graph is \emph{primitive} if both the graph and its complement are connected. A \emph{base} of a graph is a set of vertices whose pointwise stabiliser in the automorphism group is trivial. Two families of primitive strongly regular graphs have bases of linear size: the \emph{triangular graphs} $L(K_q)$, whose vertices are the $2$-subsets of a $q$-set, and the \emph{square lattice graphs} $L(K_{q,q})$, whose vertices are the cells of a $q\times q$ grid. In both cases a vertex only specifies two of the underlying points, rows or columns, and permuting the unused ones fixes every chosen vertex. Our next theorem shows that these are the only exceptions.

\begin{theorem}\label{thm:base}
There is an absolute constant $C$ with the following property. Let $G$ be a primitive strongly regular graph of order $n$ that is neither a triangular graph, nor a square lattice graph, nor the complement of one of these. Then there is a set $S$ of at most $C\log n$ vertices such that individualising the vertices of $S$ and running colour refinement yields a discrete colouring. In particular, $S$ is a base of $G$ and $|\Aut(G)|\le n^{C\log n}$.
\end{theorem}

Babai conjectured that primitive strongly regular graphs other than the triangular graphs, the square lattice graphs and their complements have automorphism groups of quasipolynomial order~\cite{Bab14,Bab15}. Theorem~\ref{thm:base} confirms this conjecture with the bound $\exp(O(\log^2 n))$. Previously, bases of size $O(\log n)$ were known for the geometric strongly regular graphs that arise from Steiner $2$-designs and nets~\cite{Mil78,BW13,CST13}, see~\cite{Bab15}, and the best general bounds on $|\Aut(G)|$ were of the form $\exp(\tilde O(n^{c}))$ for constants $0<c\le 1/3$~\cite{Spi96,Bab14,BCSTW13}.

\subsection{Techniques}

We prove the upper bound by individualisation and refinement. Individualising a vertex gives it a colour of its own; we then refine the colouring by colour refinement. If individualising $t$ vertices makes the refined colouring discrete, then $\WLdim(G)\le t+1$ (Lemma~\ref{lem:individualisation}). Hence the task is to find $O(\log n)$ vertices whose individualisation makes every vertex distinguishable. We may assume that $G$ is primitive and that $d\le(n-1)/2$. Let $-m$ be the least eigenvalue of $G$ and $r=\lambda/\mu$.

We measure progress separately for each pair of vertices $x,y$ that colour refinement has not yet distinguished. As long as they have the same colour, every neighbour $u$ of $x$ outside $N(y)\cup\{y\}$ must share its colour with some neighbour of $y$, in every stable refinement; so $N(y)$ is a \emph{list} of possible witnesses for $u$. We weight $u$ by the reciprocal of the length of its shortest list, and the pair by the total weight of the lists that it forces. A random individualisation step gains weight in two ways. It shortens lists, by making visible a function whose value a witness must share. And it passes lists on along a relation that colour refinement sees, as related vertices have related witnesses. The progress lemma (Section~\ref{sec:progress}) shows that if the two effects are available in a balanced way, one step decreases the sum of the reciprocal weights of all such pairs by a constant fraction in expectation; so $O(\log n)$ steps make the colouring discrete.

If $\lambda>3m\mu$, then a classical theorem of Neumaier, in a recent strengthening by Koolen, Lv, Markowsky and Park~\cite{KLMP25}, shows that $G$ is the point graph of a net or the block graph of a Steiner $2$-design. Then $G$ has a family of cliques, the \emph{lines}, such that every edge lies on exactly one line and every vertex lies on $m$ lines; for a Steiner design, these are the lines of the dual design. Colour refinement sees the lines only through their vertices. Following Babai and Wilmes~\cite{BW13}, we use sets of lines whose numbers of lines through a vertex are determined by the colour of the vertex, and we measure progress on lists of lines. Individualising the two ends of a random edge shortens the lists of the lines through the first end, and it passes lists on between the lines through a common vertex of the line through both ends (Section~\ref{sec:geometric}).

\begin{figure}[t]
\centering
\begin{tikzpicture}[x=1cm,y=-.84cm,font=\footnotesize,
 arm/.style={line width=.6pt,ink!65},
 cond/.style={font=\scriptsize,text=ink,inner sep=1.5pt,anchor=south west},
 dot/.style={circle,fill=ink,inner sep=1.15pt},
 leaf/.style={rounded corners=2pt,line width=.5pt,anchor=west,inner xsep=4pt,inner ysep=0pt,
   minimum height=1.32em,text width=7.3cm,text depth=.25ex},
 sec/.style={font=\scriptsize,anchor=west,text=ink!75}]
 \def\xL{6.3}
 \def\yA{0}\def\yB{1}\def\yC{2}\def\yD{3}\def\yE{4}\def\yF{5}\def\yG{6}
 \coordinate (dense) at (5.2,4.5);
 \coordinate (two)   at (4.3,3.75);
 \coordinate (large) at (2.85,4.875);
 \coordinate (ng)    at (1.7,3.4375);
 \coordinate (geo)   at (1.7,0.5);
 \coordinate (root)  at (0.35,1.96875);
 \foreach \p/\c/\lab in {
   root/geo/{$\lambda>3m\mu$}, root/ng/{$\lambda\le3m\mu$},
   ng/large/{$r\ge r_0$}, large/two/{$M\ge r^{1/10}$}, two/dense/{dense}}
  {\draw[arm] (\p) |- (\c); \path (\p |- \c) node[cond] {\lab};}
 \foreach \p/\y/\lab in {
   geo/\yA/{$m=2$}, geo/\yB/{$m\ge3$}, ng/\yC/{$r<r_0$},
   two/\yD/{usable}, dense/\yE/{shrinks}, dense/\yF/{stuck},
   large/\yG/{$M<r^{1/10}$}}
  {\draw[arm] (\p) |- (\xL,\y); \path (\p |- 0,\y) node[cond] {\lab};}
 \foreach \c in {root,geo,ng,large,two,dense} \node[dot] at (\c) {};
 \node[anchor=east,inner sep=3pt] at (root) {$G$};
 \foreach \y/\fc/\dc/\txt/\rf in {
   \yA/geofill/ink!40/{triangular or lattice graph: $\WL{2}$ suffices}/{Prop.~\ref{prop:lattice}},
   \yB/geofill/ink!40/{a random edge, with lists of lines}/{Prop.~\ref{prop:geometric}},
   \yC/uniffill/unifink!60/{a random vertex or~\cite{Bab80}}/{Lem.~\ref{lem:small-r}},
   \yD/singlefill/singleink!60/{take the marked set, or let it grow}/{Lem.~\ref{lem:growth}},
   \yE/edgefill/edgeink!60/{shrink the set by small cuts}/{Lem.~\ref{lem:reduction}},
   \yF/edgefill/edgeink!60/{many lines: cut a line}/{Lem.~\ref{lem:cuts}},
   \yG/growfill/growink!60/{one mark and six averaging steps}/{Lem.~\ref{lem:averaging}}}
  {\node[leaf,fill=\fc,draw=\dc] at (\xL,\y) {\txt\hfill{\scriptsize\rf}};}
 \def\xS{14.0}
 \foreach \ya/\yb/\lab in {\yA/\yB/{Sec.~\ref{sec:geometric}}, \yC/\yC/{Sec.~\ref{sec:nongeometric}},
   \yD/\yF/{Sec.~\ref{sec:two-marks}}, \yG/\yG/{Sec.~\ref{sec:averaging}}}
  {\draw[ink!45,line width=.5pt] (\xS,\ya-.38) -- ++(.09,0) |- (\xS,\yb+.38);
   \node[sec] at (\xS+.14,{(\ya+\yb)/2}) {\lab};}
\end{tikzpicture}
\caption{The cases of the proof of the upper bounds, for a primitive strongly regular graph $G$ with $d\le(n-1)/2$. Every branching is labelled with the conditions that select its branches, and every leaf names the argument that settles the case and the result that completes it. The labels \emph{usable} and \emph{dense} refer to the two cases of Lemma~\ref{lem:two-marks}, and \emph{shrinks} and \emph{stuck} to those of Lemma~\ref{lem:reduction}. Except in the first leaf and in Babai's argument, the case is settled by a random individualisation step to which the progress lemma applies; below the second leaf, it applies through the pair criterion.}\label{fig:cases}
\end{figure}
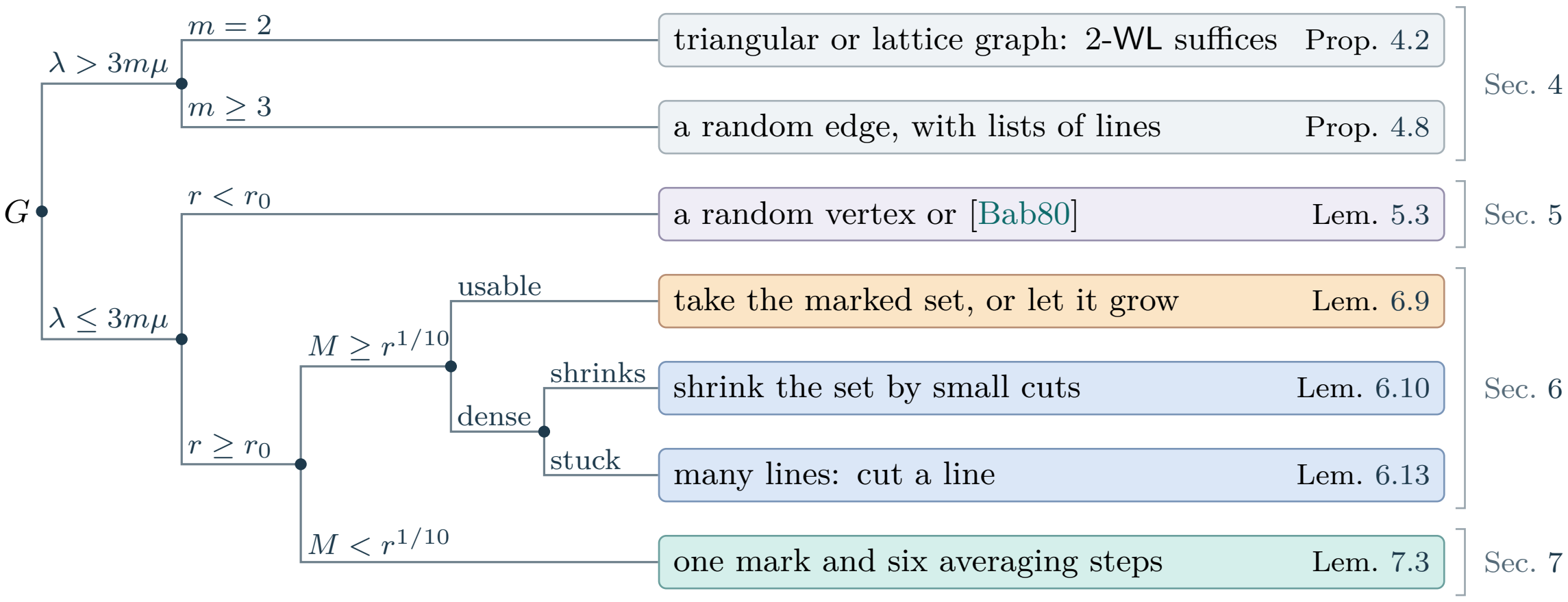

If $\lambda\le3m\mu$, the lists are lists of vertices. A random individualisation step makes a nonnegative function $f$ visible, for instance a multiple of the indicator of a common neighbourhood of the individualised vertices, and the neighbour averages of $f$ serve as labels that a witness must share. The progress lemma then reduces to a single pair estimate: positive labels are large, and the labels of two distinct vertices have a bounded expected product (Section~\ref{sec:pair-criterion}). As two adjacent vertices have $r$ times as many common neighbours as two non-adjacent ones, $f$ must be spread over at least about $r$ vertices, and over much fewer than $n/d$ vertices. If $r$ is bounded, a single random vertex suffices. Otherwise we build $f$ from common neighbourhoods of $h$ random vertices, where $h$ is chosen so that such a common neighbourhood is small but not tiny. One number $M$ decides the construction: the expected number of ways to choose a second vertex in a common neighbourhood, when common neighbourhoods are weighted by their sizes (Figure~\ref{fig:cases}). If $M\ge r^{1/10}$, we mark two vertices of a common neighbourhood, weighting it by its number of pairs. Either the marked set often has a size that we can use; then we let it grow, by intersecting its neighbourhood with that of an independent copy and with random neighbourhoods. Or most marked pairs are edges, as edges have $r^h$ times as many extensions; then the marked set is dense. We shrink a dense set by individualising vertices that have few neighbours in it. If this is impossible, a walk count together with the least eigenvalue shows that most edges lie on large cliques, and cutting such a clique with one or two random neighbourhoods gives the set we need. If $M<r^{1/10}$, we mark one vertex next to a random edge, and we average the resulting function six times, alternating neighbour averages, which spread it out, with intersections with random neighbourhoods, which keep its positive values large. All constants are absolute, if astronomically large.

For the lower bound, the graphs in Theorem~\ref{thm:lower} are the Latin square graphs of two groups $\Gamma_0,\Gamma_1$ that share a large abelian normal subgroup $M$ and agree on most of their multiplication. In $\Gamma_0$, the subgroup $M$ has a complement; in $\Gamma_1$ it does not, because a complement would have to satisfy a system of linear equations whose sum is the identity $0=1$, obtained from a trace. However, every subsystem supported on a subspace of small dimension is solvable, and solutions extend when the subspace grows. The extension property follows from a rank bound that is proved with symmetric dimension expanders over $\F$. Duplicator uses the local solutions as partial isomorphisms between the groups and thereby wins the bijective pebble game on the Latin square graphs.

\subsection{Related work}

Bounds on the Weisfeiler--Leman dimension are known for many graph classes, for instance planar graphs~\cite{KPS19}, graphs of bounded tree-width and graphs with excluded minors~\cite{Gro17}; we refer to the surveys~\cite{Kie20,GN21}. For strongly regular graphs, large families of bounded Weisfeiler--Leman dimension have been found recently~\cite{CGGP23}. The Weisfeiler--Leman dimension of groups, which is closely related to that of their Latin square graphs, was studied by Brachter and Schweitzer~\cite{BS20} and subsequent work; their examples, built from Cai--F\"urer--Immerman graphs, are groups of class two and exponent $p$ that are identified by $\WL{3}$.

The upper bound uses individualisation and refinement in the tradition of Babai's work on strongly regular graphs~\cite{Bab80,Bab14,Bab15} and its continuation by Spielman~\cite{Spi96}, Babai, Chen, Sun, Teng and Wilmes~\cite{BCSTW13}, Sun and Wilmes~\cite{SW15}, and Wilmes~\cite{Wil16}. The geometric case relies on the classification of strongly regular graphs with large $\lambda$ due to Neumaier~\cite{Neu79} and Koolen, Lv, Markowsky and Park~\cite{KLMP25}, and it adapts the approach of Babai and Wilmes~\cite{BW13} to Steiner designs (see also Chen, Sun and Teng~\cite{CST13}). The lower bound uses dimension expanders, see Lubotzky and Zelmanov~\cite{LZ08} and Dvir and Shpilka~\cite{DS11}. Random linear maps are dimension expanders by a counting argument, see Forbes and Guruswami~\cite{FG15} and Jezernik and Reineke~\cite{JR26}; we need a symmetric variant, and we prove its existence by the analogous count.

\subsection{Organisation}

Section~\ref{sec:prelims} collects preliminaries. Section~\ref{sec:progress} introduces lists and proves the progress lemma, which turns a random individualisation step that shortens and passes on lists into $O(\log n)$ individualisations. Section~\ref{sec:geometric} applies it to the geometric case $\lambda>3m\mu$, with lists of lines. Sections~\ref{sec:nongeometric}--\ref{sec:averaging} treat the case $\lambda\le3m\mu$, with lists of vertices. Section~\ref{sec:nongeometric} reduces the progress lemma to a single pair estimate and settles bounded $r$ with a single random vertex. Section~\ref{sec:two-marks} settles the case $M\ge r^{1/10}$ with two marks, and Section~\ref{sec:averaging} the case $M<r^{1/10}$ with one mark; it also completes the proofs of Theorems~\ref{thm:upper} and~\ref{thm:base}. Figure~\ref{fig:cases} shows how the cases fit together. Section~\ref{sec:lower} proves Theorem~\ref{thm:lower}; it can be read independently of Sections~\ref{sec:progress}--\ref{sec:averaging}.

\subsection{Note on the independent work}
\label{sec:independent}
Dbouk, Germany, Mouawad and Najem~\cite{DGMN26} independently proved Theorem~\ref{thm:upper} and the bounds on base size and automorphism group order in Theorem~\ref{thm:base}. For the graphs covered by the latter theorem, they show that naming $O(\log n)$ vertices as constants makes every vertex definable in counting logic with a bounded number of variables. A key ingredient is to count walks with restrictions on the intermediate vertices. Our argument with lists of possible witnesses shows that ordinary colour refinement suffices after $O(\log n)$ individualisations. Dbouk et al.\ also obtain a logarithmic lower bound, constructing rigid strongly regular graphs with $\lambda=\mu$ and Weisfeiler--Leman dimension $(\tfrac14+o(1))\log_2 n$. As in our proof of Theorem~\ref{thm:lower}, Duplicator plays the bijective pebble game by extending local solutions of a globally inconsistent system of linear equations over $\F$. In their construction from affine designs, these solutions specify translations within fibres. In ours, they yield local sections of a group extension and hence partial isomorphisms of the Latin square graphs.

\subsection{AI Disclosure and formalisation}

The results of this paper were obtained in a series of
interactions with ChatGPT Astra 6, 6.2 and 6.3, and Claude
Opus 5.5. These tools contributed substantially to the
discovery of the proofs, their subsequent simplification
and organisation, and the preparation of the manuscript.

The main theorems have also been formalised in Lean with
the assistance of Claude Opus 5.5 and ChatGPT Astra 6.3.
The formal proofs occasionally differ from those presented
in this paper. The formalisation is available at
\url{https://github.com/novotnyt/wl-srg}.

\section{Preliminaries}\label{sec:prelims}

All graphs are finite, simple and undirected. For a graph $G$ we write $V(G)$ and $E(G)$ for its vertex and edge sets and $n=|V(G)|$. For $v\in V(G)$, $N(v)$ is the set of neighbours of $v$, and $N[v]=N(v)\cup\{v\}$. For $S\subseteq V(G)$ we put $N(S)=\bigcup_{v\in S}N(v)$ and $N[S]=N(S)\cup S$; note that $N(S)$ may intersect~$S$. For $S,T\subseteq V(G)$, $e(S,T)$ is the number of \emph{ordered} pairs $(s,t)\in S\times T$ with $st\in E(G)$; thus $e(S,S)$ is twice the number of edges of $G[S]$, and we write $e(S)=e(S,S)$. The adjacency matrix of $G$ is $A$, with entries $A_{xy}\in\{0,1\}$, and $I$ and $J$ denote the identity and the all-ones matrix. We view functions $f\colon V(G)\to\mathbb R$ as vectors, write $f_v=f(v)$, and write $\langle f\rangle=\frac1n\sum_vf_v$ for the average of $f$. For $S\subseteq V(G)$, $\one_S$ is the indicator function of $S$, and $\one=\one_{V(G)}$; for a statement $\mathcal E$, $\one[\mathcal E]$ is $1$ if $\mathcal E$ holds and $0$ otherwise. If $G$ is $d$-regular, then $P=A/d$ is its \emph{random-walk matrix}, so $(Pf)_v$ is the average of $f$ over $N(v)$.

The notation $O(\cdot)$, $\Omega(\cdot)$ and $\Theta(\cdot)$ hides absolute constants.

\subsection{Colourings, visibility and the Weisfeiler--Leman algorithm}

A \emph{colouring} of $G$ is a map $\chi$ from $V(G)$ to some set of colours. Its colour classes are the nonempty fibres of $\chi$; we identify colourings that have the same colour classes. The colouring $\chi$ \emph{distinguishes} two vertices $v$ and $w$ if $\chi(v)\ne\chi(w)$. A vertex is a \emph{singleton} if its colour class has size one, and $\chi$ is \emph{discrete} if all vertices are singletons. Following~\cite{GN21}, a colouring $\chi'$ \emph{refines} $\chi$, written $\chi'\preceq\chi$, if $\chi'(v)=\chi'(w)$ implies $\chi(v)=\chi(w)$. A colouring is \emph{stable} if any two vertices of the same colour have the same number of neighbours in every colour class. \emph{Colour refinement} computes the coarsest stable colouring refining a given initial colouring.

\begin{definition}
A set $S\subseteq V(G)$ is \emph{visible} in a colouring $\chi$ if it is a union of colour classes of $\chi$. A function on $V(G)$ is \emph{visible} in $\chi$ if it is constant on the colour classes of $\chi$; so $S$ is visible if and only if $\one_S$ is.
\end{definition}

The following observation is used throughout the paper without further mention.

\begin{remark}\label{rem:visible}
Let $\chi$ be a stable colouring, let $S,T$ be visible sets and let $f$ be a visible function. Then $S\cup T$, $S\cap T$, $V(G)\setminus S$, the function $Af$ and, for every $j\ge0$, the sets $\{v:|N(v)\cap S|=j\}$ and $\{v:|N(v)\cap S|\ge j\}$ are visible. In particular $N(S)$ is visible. A set or function that is visible in $\chi$ is visible in every colouring $\chi'\preceq\chi$.
\end{remark}

For a tuple $\bar u=(u_1,\ldots,u_t)$ of vertices we write $(G,\bar u)$ for the graph $G$ in which $u_1,\ldots,u_t$ are \emph{individualised}, that is, each $u_i$ receives an initial colour of its own. We write $\chi_{\bar u}$ for the colouring that colour refinement computes on $(G,\bar u)$, that is, the coarsest stable colouring of $G$ in which $u_1,\ldots,u_t$ are singletons. For tuples $\bar u$ and $\bar w$, we write $\bar u\bar w$ for their concatenation; every stable colouring in which all entries of $\bar u\bar w$ are singletons refines $\chi_{\bar u}$, so $\chi_{\bar u\bar w}\preceq\chi_{\bar u}$.

For $k\ge1$, the \emph{$k$-dimensional Weisfeiler--Leman algorithm} $\WL{k}$ computes a stable colouring of the $k$-tuples of vertices; for $k=1$ it is colour refinement. We refer to~\cite{CFI92,Gro17,Kie20} for the definition. We only use the \emph{vertex colouring} $\chi^{k}_{G,\bar u}$, which assigns to $v$ the colour of the tuple $(v,\ldots,v)$ computed by $\WL{k}$ on $(G,\bar u)$; so $\chi^1_{G,\bar u}=\chi_{\bar u}$. Let $\Cnt{k+1}$ denote first-order logic with counting quantifiers $\exists^{\ge j}$ and at most $k+1$ variables.

\begin{theorem}[\cite{CFI92,IL90,Hel96}]\label{thm:cfi}
Let $k\ge1$. $\WL{k}$ distinguishes $(G,\bar u)$ from $(H,\bar v)$ if and only if some $\Cnt{k+1}$-sentence (with the individualised vertices as constants) distinguishes them, if and only if Spoiler has a winning strategy in the bijective $(k+1)$-pebble game on them. Moreover, two vertices have the same colour in $\chi^k_{G,\bar u}$ if and only if they satisfy the same $\Cnt{k+1}$-formulas with one free variable in $(G,\bar u)$; in particular, every colour class is definable by such a formula.
\end{theorem}

Two vertices with the same $\Cnt{k+1}$-type have the same number of neighbours in every $\Cnt{k+1}$-definable set. Hence $\chi^k_{G,\bar u}$ is a stable colouring, and $\chi^k_{G,\bar u}\preceq\chi_{\bar u}$. The \emph{Weisfeiler--Leman dimension} $\WLdim(G)$ of $G$ is the least $k\ge1$ such that $\WL{k}$ distinguishes $G$ from every graph not isomorphic to $G$. A graph and its complement have the same colourings $\chi^k_{G,\bar u}$, so they have the same Weisfeiler--Leman dimension. The following lemma turns individualisation into a bound on the dimension. It is folklore; see~\cite[Lemma~2.2]{KN24} for the case of a single individualised vertex. We include the short argument because we need the precise form.

\begin{lemma}\label{lem:individualisation}
Let $k\ge1$ and let $\bar u$ be a $t$-tuple of vertices of $G$ such that $\chi^k_{G,\bar u}$ is discrete. Then $\WLdim(G)\le t+k$, and $\{u_1,\ldots,u_t\}$ is a base of $G$.
\end{lemma}

\begin{proof}
By Theorem~\ref{thm:cfi}, every vertex $w$ is defined in $(G,\bar u)$ by a $\Cnt{k+1}$-formula $\varphi_w(x)$. Replace the constants $u_1,\ldots,u_t$ by new variables $y_1,\ldots,y_t$ and rename the variables of each $\varphi_w$ so that all formulas use the same $k+1$ variables, including two variables $x$ and $x'$. Let $\psi$ be the sentence
\begin{align*}
 \exists\bar y\Bigl(&\bigwedge_{w}\exists^{=1}x\,\varphi_w(x,\bar y)\ \wedge\
 \forall x\bigvee_w\varphi_w(x,\bar y)\ \wedge\
 \bigwedge_{w\ne w'}\neg\exists x\bigl(\varphi_w(x,\bar y)\wedge\varphi_{w'}(x,\bar y)\bigr)\\
 &\wedge\ \bigwedge_{w,w'}\forall x\forall x'\bigl(\varphi_w(x,\bar y)\wedge\varphi_{w'}(x',\bar y)\to\epsilon_{ww'}(x,x')\bigr)\Bigr),
\end{align*}
where $\epsilon_{ww'}(x,x')$ is $E(x,x')$ if $ww'\in E(G)$ and $\neg E(x,x')$ otherwise. It has $t+k+1$ variables and holds in $G$. In every graph $H\models\psi$, the map sending $w$ to the unique realisation of $\varphi_w$ is an isomorphism from $G$ to $H$. By Theorem~\ref{thm:cfi}, $\WL{(t+k)}$ distinguishes $G$ from every non-isomorphic graph. Finally, an automorphism of $G$ fixing $u_1,\ldots,u_t$ preserves the discrete colouring $\chi^k_{G,\bar u}$ and is therefore the identity.
\end{proof}

\subsection{Strongly regular graphs}

Let $G$ be strongly regular with parameters $(n,d,\lambda,\mu)$. Its complement is strongly regular with parameters $(n,n-d-1,n-2d+\mu-2,n-2d+\lambda)$. The graph $G$ is \emph{imprimitive} if $\mu=0$, in which case it is a disjoint union of cliques of the same size, or if $\mu=d$, in which case it is a complete multipartite graph with parts of the same size; otherwise $G$ is \emph{primitive}. The property of being strongly regular with given parameters can be expressed in $\Cnt{3}$. Hence every graph that $\WL{2}$ does not distinguish from $G$ is strongly regular with the same parameters, and $\WL{2}$ identifies the imprimitive strongly regular graphs, which are determined by their parameters.

Counting the neighbours of the neighbours of a vertex gives
\begin{equation}\label{eq:A2}
 A^2=(d-\mu)I+(\lambda-\mu)A+\mu J,
 \qquad\text{and in particular}\qquad
 (n-d-1)\mu=d(d-1-\lambda).
\end{equation}
Two distinct vertices have at most $L=\max\{\lambda,\mu\}$ common neighbours, whereas two independent uniformly random vertices have $d^2/n$ common neighbours on average. If $d\le(n-1)/2$, then~\eqref{eq:A2} gives
\begin{equation}\label{eq:mu-upper}
 \mu=\frac{d(d-1-\lambda)}{n-d-1}\le\frac{2d(d-1)}{n-1}\le\frac{2d^2}n .
\end{equation}
For a primitive $G$, the matrix $A$ has the eigenvalue $d$ on the constant vectors, and two further eigenvalues $\theta>0>-m$ on their orthogonal complement $\one^\perp$. By~\eqref{eq:A2} they are the roots of $x^2-(\lambda-\mu)x-(d-\mu)$, so
\begin{equation}\label{eq:eigen}
 d=\mu+\theta m,\qquad \lambda=\mu+\theta-m .
\end{equation}

\begin{lemma}\label{lem:srg-basic}
Let $G$ be a primitive strongly regular graph with parameters $(n,d,\lambda,\mu)$ and eigenvalues $d,\theta,-m$.
\begin{enumerate}[(a)]
 \item\label{it:integral} If $\lambda>\mu$, then $\theta$ and $m$ are integers and $m\ge2$.
 \item\label{it:walks} $(A^3)_{xx}=d\lambda$ for all $x$, and $(A^3)_{xy}\le d+\lambda L+d\mu$ for all $x\ne y$.
\end{enumerate}
\end{lemma}

\begin{proof}
(a) This is well known~\cite{BvM22}: if $\theta$ is irrational, then $G$ is a conference graph, which has $\lambda=\mu-1$; and a connected graph whose least eigenvalue is at least $-1$ is complete.

(b) $(A^3)_{xy}=\sum_{w\in N(x)}(A^2)_{wy}$; now use~\eqref{eq:A2}.
\end{proof}

We also use Neumaier's bound on $\mu$.

\begin{theorem}[Neumaier~\cite{Neu79}]\label{thm:neumaier}
Every primitive strongly regular graph with integral least eigenvalue $-m$ satisfies $\mu\le m^3(2m-3)$.
\end{theorem}

\section{Progress by lists}\label{sec:progress}

Our upper bounds come from individualising a few vertices and running colour refinement. A single individualisation rarely distinguishes a given pair of vertices, so we need to measure partial progress. Suppose that colour refinement has not yet distinguished two vertices $x$ and $y$, and let $u$ be a neighbour of $x$ outside $N[y]$. As long as $x$ and $y$ have the same colour in a stable colouring, $y$ has as many neighbours of the colour of $u$ as $x$ has, so some neighbour of $y$ has the colour of $u$. Thus $N(y)$ is a \emph{list} of candidates for a vertex of the colour of $u$, and a short list is a strong constraint. We give a vertex whose shortest list has $s$ elements the weight $1/s$. There are two ways to gain weight:
\begin{itemize}
 \item \emph{shorten a list}: halving its length doubles the weight;
 \item \emph{pass a list on}: if $k$ new vertices each receive a list with at most $ks$ elements from a list with $s$ elements, their combined weight is at least $1/s$.
\end{itemize}
We measure a pair of vertices that colour refinement has not distinguished by the total weight of the lists that it forces. The progress lemma (Lemma~\ref{lem:progress}) shows that one random individualisation step, which shortens and passes on lists, decreases the sum of the reciprocal weights of all such pairs by a fixed fraction in expectation. This gives the logarithm. Sections~\ref{sec:nongeometric}--\ref{sec:averaging} apply the lemma as it stands; Section~\ref{sec:geometric} applies it to lists of lines of a geometry, with the same proof.

Throughout this section, $G$ is a graph with $n\ge2$ vertices.

\subsection{Lists}\label{sec:lists}

An \emph{undistinguished pair} of a colouring $\chi$ is an ordered pair $(x,y)$ of distinct vertices with $\chi(x)=\chi(y)$.

\begin{definition}\label{def:lists}
Let $(x,y)$ be an undistinguished pair of a stable colouring $\chi$. A \emph{list} for a vertex $u$ is a set $S\subseteq V(G)\setminus\{u\}$ such that for every stable colouring $\chi'\preceq\chi$ with $\chi'(x)=\chi'(y)$, some vertex of $S$ has the colour $\chi'(u)$. The \emph{weight} $a_u$ of $u$ is $1/|S|$ for a shortest list $S$ for $u$, and $0$ if $u$ has no list.
\end{definition}

The list is fixed, but its vertex of the colour of $u$ may depend on $\chi'$. For example, $N(y)$ is a list for every $u\in N(x)\setminus N[y]$, as we saw above. Equivalently, a list for $u$ is a set $S\not\ni u$ that meets every set that is visible in $\chi'$ and contains $u$, for every such $\chi'$, as the colour class of $u$ is the smallest such set.

Lists are nonempty, so weights lie in $[0,1]$. Lists depend on $\chi$ and on $(x,y)$. If $\chi''\preceq\chi$ is stable and $\chi''(x)=\chi''(y)$, then every list with respect to $\chi$ is a list with respect to $\chi''$; so weights never decrease as long as $x$ and $y$ are not distinguished.

We add up the weights on a fixed set $R$ of vertices, the \emph{tracked} vertices; this lets us ignore vertices that a random step rarely reaches. The \emph{weight} of $(x,y)$ in $\chi$ is
\[
 W=\sum_{u\in R}a_u .
\]
It is at most $n$.

\subsection{Random individualisation steps}\label{sec:rules}

A \emph{random tuple} $\bar u$ is a tuple of vertices drawn from some probability distribution, possibly together with further random data, which are not individualised. We use it as one step of individualisation: if $\bar v$ is the tuple of vertices individualised so far, we draw $\bar u$ and pass from $\chi_{\bar v}$ to $\chi_{\bar v\bar u}$. For an undistinguished pair of $\chi_{\bar v}$ with weight $W$, let $W'$ be its weight in $\chi_{\bar v\bar u}$ if it is still an undistinguished pair of $\chi_{\bar v\bar u}$, so that $W'\ge W$, and put $1/W'=0$ otherwise. In either case, the step decreases $1/W$ by the fraction $1-W/W'$.

Conditioning on an event of positive probability, or reweighting the probability space, gives a new random tuple; we use this freely. If an event has probability at least $q$, then conditioning on it multiplies the expectation of every nonnegative random variable by at most $1/q$. Random tuples drawn together can be concatenated, and as $\chi_{\bar u\bar w}\preceq\chi_{\bar u}$, every set or function that is visible in $\chi_{\bar u}$ is visible in $\chi_{\bar u\bar w}$.

A random step shortens lists by making a function on the vertices visible: a vertex of the colour of $u$ must have the same value as $u$. It passes lists on along a relation that colour refinement sees: a vertex of the colour of $u$ has as many related vertices of every colour as $u$.

\begin{definition}\label{def:rules}
Let $\bar u$ be a random tuple, and suppose that, together with $\bar u$, we draw a \emph{label} $\rho_u\ge0$ for every vertex $u$ and a symmetric relation $\Gamma$ on $V(G)$. Write $\Gamma(u)$ for the set of vertices related to $u$, and $\Gamma(S)=\bigcup_{u\in S}\Gamma(u)$ for $S\subseteq V(G)$. Let $D\ge1$, and suppose that every nonempty $\Gamma(u)$ contains $u$ and has at most $D$ elements. Then $\bar u$ \emph{obeys the list rules} if the following holds always, for every tuple $\bar v$, every pair that is undistinguished in both $\chi_{\bar v}$ and $\chi_{\bar v\bar u}$, every vertex $u$ and every list $S$ for $u$ with respect to $\chi_{\bar v}$:
\begin{itemize}
 \item \emph{Restriction.} If $\rho_u>0$, then the vertices of $S$ with the label $\rho_u$ form a list for $u$ with respect to $\chi_{\bar v\bar u}$.
 \item \emph{Transfer.} Every $w\in\Gamma(u)\setminus\Gamma(S)$ has the list $\Gamma(S)$ with respect to $\chi_{\bar v\bar u}$.
\end{itemize}
\end{definition}

Restriction shortens a list by a factor of about $\rho_u$ divided by the average label on the list. Transfer passes a list with $|S|$ elements to up to $D$ vertices, each receiving a list with at most $D|S|$ elements.

\subsection{The progress lemma}\label{sec:progress-lemma}

For progress, the labels must be zero or large, so that a positive label shortens a list a lot, and roughly pairwise independent, so that this happens at many vertices at once. The relation must reach many tracked vertices, and the related sets of two vertices must rarely overlap; otherwise passed lists would collide.

\begin{lemma}[Progress lemma]\label{lem:progress}
Let $B\ge2$ and $\eta>0$, and let a random tuple obey the list rules. Suppose that for every tuple $\bar v$, every undistinguished pair of $\chi_{\bar v}$ has weight at least $1/B$, that all positive labels are at least $4B$, and that for every tracked vertex $u$ and every vertex $v\ne u$,
\begin{gather}
 \E\rho_u\ge1,\qquad\E[\rho_u\rho_v]\le B,\qquad\eta\,\E\rho_u^2\le B,\label{eq:progress-labels}\\
 \E|(\Gamma(u)\cap R)\setminus\{u\}|\ge\frac DB,\qquad\E|\Gamma(u)\cap\Gamma(v)|\le\eta D .\label{eq:progress-relation}
\end{gather}
Then for every tuple $\bar v$, every undistinguished pair of $\chi_{\bar v}$ satisfies $\E[1-W/W']\ge1/(64B^4)$.
\end{lemma}

The parameter $\eta$ connects the two rules. If the labels are concentrated on few vertices, then a step may miss all vertices that carry much of the weight; but then small overlaps let these vertices pass their lists on to many different vertices. The proof makes this trade-off precise.

\begin{proof}
Fix a tuple $\bar v$ and an undistinguished pair of $\chi_{\bar v}$ of weight $W$, and let $\delta=1-W/W'$ be the relative decrease of $1/W$. For a tracked vertex $u$, call $b_u=a_u/W$ its \emph{share}; the shares add up to $1$. A tracked vertex is \emph{heavy} if its share exceeds $4B^2\eta$, and \emph{light} otherwise. Let $\beta$ be the sum of the light shares. For every tracked vertex $u$ with $a_u>0$, fix a shortest list $S_u$ before the step.

We first shorten the lists of light vertices. Call a light vertex $u$ with $a_u>0$ a \emph{hit} if $\rho_u>0$ and the average label on $S_u$ is at most $2B$. As $u\notin S_u$, the expected product of $\rho_u$ and the average label on $S_u$ is at most $B$, so the outcomes on which this average exceeds $2B$ contribute at most $1/2$ to $\E\rho_u$. Let $Z=\sum b_u\rho_u$, summed over the hits. As $\E\rho_u\ge1$, and as the light shares are at most $4B^2\eta$,
\[
 \E Z\ge\frac\beta2,\qquad\E Z^2\le B\beta^2+\frac B\eta\sum_{u\text{ light}}b_u^2\le B\beta^2+4B^3\beta\le5B^3\beta,
\]
where the two terms in the middle come from pairs of distinct and of equal vertices. If $u$ is a hit and the pair remains undistinguished, restriction keeps at most $2B|S_u|/\rho_u$ elements of $S_u$, so the weight of $u$ is multiplied by at least $\rho_u/(2B)\ge2$, and it grows by at least $a_u\rho_u/(4B)$. As weights never decrease, $W'/W-1\ge Z/(4B)$, and hence $\delta\ge Z/(4B+Z)$; this also holds if the pair is distinguished, as then $\delta=1$. The Cauchy--Schwarz inequality, applied to $\sqrt\delta$ and $\sqrt{Z(4B+Z)}$, gives
\[
 (\E Z)^2\le\E\delta\cdot\bigl(4B\E Z+\E Z^2\bigr).
\]
Dividing by $(\E Z)^2$ and using the bounds on $\E Z$ and $\E Z^2$ gives, if $\beta>0,$
\begin{equation}\label{eq:light}
 \beta\le(8B+20B^3)\,\E\delta,
\end{equation}
and this holds trivially if $\beta=0$.

We now pass the lists of heavy vertices on. Let $H$ be the set of heavy vertices. As the shares add up to $1$, we have $|H|<1/(4B^2\eta)$, and as $W\ge1/B$, every $u\in H$ has $|S_u|=1/(b_uW)<1/(4B\eta)$; so $|S_u|+|H|\le(B+1)/(4B^2\eta)\le1/(2B\eta)$. For $u\in H$, the \emph{recipients} of $u$ are the tracked vertices in $\Gamma(u)\setminus\{u\}$ outside $\Gamma(S_u\cup(H\setminus\{u\}))$. They are light, as every $w\in H\setminus\{u\}$ with $\Gamma(w)\ne\emptyset$ lies in $\Gamma(w)$. Different heavy vertices have disjoint sets of recipients, as a recipient of $u$ that is related to another $u'\in H$ would lie in $\Gamma(u')\subseteq\Gamma(H\setminus\{u\})$. By transfer, if the pair remains undistinguished, every recipient $w$ of $u$ has the list $\Gamma(S_u)$, which has at most $D|S_u|$ elements, so $a'_w\ge a_u/D$, where $a'_w$ is the weight after the step. Each of the at most $1/(2B\eta)$ vertices $v\in S_u\cup(H\setminus\{u\})$ excludes $|\Gamma(u)\cap\Gamma(v)|$ vertices, at most $\eta D$ in expectation, so $u$ has at least $D/B-D/(2B)=D/(2B)$ recipients in expectation.

Let $Y$ be the sum over $u\in H$ of $b_u$ times the number of recipients of $u$ divided by $D$. Then $Y\le1$, as $|\Gamma(u)|\le D$, and $\E Y\ge(1-\beta)/(2B)$. If the pair remains undistinguished, then the heavy vertices keep their weights and the recipients gain, so $W'/W\ge1-\beta+Y$; as $Y\le1$, this gives $\delta\ge(Y-\beta)/2$. This also holds if the pair is distinguished. Taking expectations and using~\eqref{eq:light},
\[
 1\le4B\,\E\delta+(1+2B)\beta\le\bigl(4B+(1+2B)(8B+20B^3)\bigr)\E\delta\le64B^4\,\E\delta,
\]
as $B\ge2$.
\end{proof}

\begin{corollary}\label{cor:progress}
Suppose that a random tuple with at most $k$ entries satisfies the hypotheses of Lemma~\ref{lem:progress}. Then there is a tuple $\bar v$ of $O(kB^4\log(Bn))$ vertices such that $\chi_{\bar v}$ is discrete.
\end{corollary}

\begin{proof}
For a tuple $\bar v$, let $\Phi(\bar v)$ be the sum of $1/W$ over all undistinguished pairs of $\chi_{\bar v}$. By Lemma~\ref{lem:progress}, $\E\,\Phi(\bar v\bar u)\le(1-1/(64B^4))\Phi(\bar v)$, so some value of $\bar u$ achieves $\Phi(\bar v\bar u)\le(1-1/(64B^4))\Phi(\bar v)$. Start with the empty tuple, for which $\Phi\le Bn^2$, and append such values $T=\lceil64B^4\ln(2Bn^3)\rceil=O(B^4\log(Bn))$ times. The final potential is at most $e^{-\ln(2Bn^3)}Bn^2=1/(2n)$. As every undistinguished pair has weight at most $n$ and so contributes at least $1/n$, the final colouring has no undistinguished pair, that is, it is discrete.
\end{proof}

\section{The geometric case}\label{sec:geometric}

In this section $G$ is a primitive strongly regular graph with $\lambda>3m\mu$. Such a graph is the collinearity graph of a geometry: it has a family of cliques, the \emph{lines}, such that every edge lies on exactly one line and every vertex lies on $m$ lines. If $m=2$, this structure is so rigid that $\WL{2}$ already identifies $G$ (Proposition~\ref{prop:lattice}). For $m\ge3$ we apply the progress lemma to lists of lines; as there are far fewer lines than vertices, lists of lines are much shorter. Colour refinement sees a set of lines only through the numbers of its lines through the vertices. Following Babai and Wilmes~\cite{BW13}, we use sets of lines for which these numbers can be read off the colours of the vertices; they play the role of the visible sets. Each step individualises the two ends of a random edge. The lines through the first end act like a random set of lines and shorten lists by restriction, and the line through both ends passes lists on between lines that meet it in the same vertex. Lemma~\ref{lem:progress} applies with constant parameters, so $O(\log n)$ individualisations make the colouring discrete (Proposition~\ref{prop:geometric}).

\subsection{Nets and Steiner designs}\label{sec:geometries}

A \emph{net} of order $t$ with $m$ parallel classes consists of $t^2$ points and $m$ partitions of the points, the \emph{parallel classes}, into $t$ \emph{lines} of size $t$ each, such that lines from different classes meet in exactly one point. Its \emph{point graph} joins two points if they lie on a common line. A \emph{Steiner $2$-design} with block size $m$ consists of a set of \emph{design points} and a family of $m$-subsets, the \emph{blocks}, such that any two design points lie in exactly one block. Its \emph{block graph} has the blocks as vertices, two blocks being adjacent if they intersect.

\begin{theorem}[Koolen, Lv, Markowsky and Park~{\cite[Theorem~1.3]{KLMP25}}]\label{thm:klmp}
Let $G$ be a primitive strongly regular graph with integral least eigenvalue $-m$. If $\lambda>3m\mu$, then $G$ is the point graph of a net with $m$ parallel classes or the block graph of a Steiner $2$-design with block size $m$.
\end{theorem}

The theorem in~\cite{KLMP25} has a smaller threshold; it improves the classical claw bound of Neumaier~\cite{Neu79}, which gives the same conclusion under a threshold quadratic in $m$. In our setting $\lambda>3m\mu>\mu$, as $m>1$, so $m$ is an integer by Lemma~\ref{lem:srg-basic}\ref{it:integral}, and Theorem~\ref{thm:klmp} applies.

In both cases we view $G$ as a geometry on its vertices. For a net, the \emph{lines} are the lines of the net. For a Steiner design, the vertices are the blocks, and for every design point $p$, the set of blocks that contain $p$ is a \emph{line}; that is, we pass to the dual design. Let $\mathcal L$ be the set of lines, and let $\mathcal L(v)$ be the set of lines through a vertex $v$. The following hold~\cite{Bos63}.
\begin{enumerate}[(G1)]
 \item\label{it:G1} Two distinct vertices are adjacent if and only if they lie on a common line, and then they lie on exactly one common line.
 \item\label{it:G2} Every vertex lies on exactly $m$ lines, and every line has exactly $t$ vertices, for some $t$.
\end{enumerate}
By~\ref{it:G1}, every line is a clique, and two distinct lines meet in at most one vertex. Counting incident pairs gives $nm=|\mathcal L|t$. For designs, counting the design points that share a block with a given one gives $|\mathcal L|=1+(m-1)t$; for nets, $|\mathcal L|=mt$. Counting common neighbours along the lines gives $\mu=m(m-1)$ and $\lambda=t-2+(m-1)(m-2)$ for nets, and $\mu=m^2$ and $\lambda=t-2+(m-1)^2$ for designs. In both cases, $\lambda>3m\mu$ implies $t-2>2m^2$; so $t>m$, and hence $(m-1)t\le|\mathcal L|\le n$.

The case $m=2$ is settled by Theorem~\ref{thm:klmp} alone.

\begin{proposition}\label{prop:lattice}
If $\lambda>3m\mu$ and $m=2$, then $G$ is a triangular graph or a square lattice graph, and $\WL{2}$ identifies $G$.
\end{proposition}

\begin{proof}
For $m=2$, a net is a $t\times t$ grid, and a Steiner design with block size two consists of all pairs of its $|\mathcal L|$ design points; so $G$ is $L(K_{t,t})$ or $L(K_{|\mathcal L|})$. Let $H$ be a graph that $\WL{2}$ does not distinguish from $G$. Then $H$ is strongly regular with the same parameters, hence with the same eigenvalues, and Theorem~\ref{thm:klmp} applies to $H$ as well. Since $\mu=2$ for square lattice graphs and $\mu=4$ for triangular graphs, and $n$ determines $t$ and $|\mathcal L|$, we obtain $H\cong G$.
\end{proof}

From now on, $m\ge3$, and $\chi$ is a stable colouring of $G$.

\subsection{What colour refinement sees}\label{sec:seeing}

Colour refinement colours vertices, so it sees a set $T$ of lines only through the numbers $|T\cap\mathcal L(v)|$ of its lines through the vertices $v$. We call $T$ \emph{readable} in $\chi$ if $|T\cap\mathcal L(v)|$ depends only on $\chi(v)$. A single line is readable if and only if its vertex set is visible; we then call the line \emph{visible}. Readable sets stay readable in refinements of $\chi$, and if $T'\subseteq T$ are readable, then so is $T\setminus T'$. If $x_0$ is a singleton, then $\mathcal L(x_0)$ is readable, as a vertex $v$ lies on $m$ lines of $\mathcal L(x_0)$ if $v=x_0$, on one if $v\in N(x_0)$, and on none otherwise.

How can colour refinement see which lines through a singleton $x_0$ meet a visible set $F$ of vertices? Let $v$ be a neighbour of $x_0$, and let $\ell$ be the line through $x_0$ and $v$. The colour of $v$ determines how many common neighbours of $x_0$ and $v$ lie in $F$ or have a neighbour in $F$. Most common neighbours of $x_0$ and $v$ lie on $\ell$; if $\ell$ meets $F$, all of these lie in $F$ or have a neighbour in $F$, and otherwise only a few do.

\begin{lemma}\label{lem:observation}
Let $x_0$ be a singleton and $F$ a visible set of at most $m$ vertices other than $x_0$. Then the set of lines through $x_0$ that meet $F$ is readable. In particular, the line through two adjacent singletons is visible.
\end{lemma}

\begin{proof}
Let $T$ be the set of lines through $x_0$ that meet $F$, and let $v$ be a vertex. If $v=x_0$ or $v\notin N(x_0)$, then $|T\cap\mathcal L(v)|$ is $|T|$ or $0$, and the colour of $v$ tells which case occurs, as $x_0$ is a singleton. So let $v\in N(x_0)$, and let $\ell$ be the line through $x_0$ and $v$; we must show that the colour of $v$ determines whether $\ell$ meets $F$. The sets $F\cup N(F)$ and $N(x_0)$ are visible. As $\chi$ is stable, the colour of $v$ determines the number of common neighbours of $x_0$ and $v$ in $F\cup N(F)$. We show that this number is at least $t-2$ if $\ell$ meets $F$, and less than $t-2$ otherwise.

If $\ell$ contains a vertex $f\in F$, then each of the $t-2$ vertices of $\ell$ other than $x_0$ and $v$ is a common neighbour of $x_0$ and $v$, and it is $f$ or adjacent to $f$. Now suppose that $\ell$ does not meet $F$. A common neighbour of $x_0$ and $v$ that does not lie on $\ell$ is the common vertex of a line through $x_0$ and a line through $v$, both other than $\ell$; by~\ref{it:G1}, there are at most $(m-1)^2$ such vertices. A common neighbour on $\ell$ is not in $F$. A vertex $f\in F$ does not lie on $\ell$, so by~\ref{it:G1} its neighbours on $\ell$ lie on distinct lines through $f$; hence $f$ has at most $m$ neighbours on $\ell$, and at most $m^2$ vertices of $\ell$ have a neighbour in $F$. In total, at most $m^2+(m-1)^2<2m^2<t-2$ common neighbours of $x_0$ and $v$ lie in $F\cup N(F)$.

For the last statement, apply the first one to a singleton $x_0$ and $F=\{x_1\}$, where $x_1$ is a singleton adjacent to $x_0$.
\end{proof}

To restrict a readable set to the lines through a singleton, we need the restriction to be readable as well.

\begin{definition}\label{def:visible-lines}
A set $T$ of lines is \emph{visible} in $\chi$ if $T$ is readable and $T\cap\mathcal L(x_0)$ is readable for every singleton $x_0$.
\end{definition}

A single line is visible if and only if the set consisting of it is visible, as $\{\ell\}\cap\mathcal L(x_0)$ is $\{\ell\}$ or empty; and $\mathcal L$ is visible. Two operations produce new visible sets: restricting to the lines through a singleton, and spreading through a visible line; they will give the two list rules of Definition~\ref{def:rules}. For a line $\ell_0$, let $\Gamma_{\ell_0}$ be the relation on lines in which two lines are related if both differ from $\ell_0$ and meet $\ell_0$ in the same vertex; we use the notation of Definition~\ref{def:rules} for it. So $\Gamma_{\ell_0}(\ell)=\mathcal L(v)\setminus\{\ell_0\}$ if $\ell\ne\ell_0$ meets $\ell_0$ in a vertex $v$, and $\Gamma_{\ell_0}(\ell)$ is empty otherwise. For a set $T$ of lines, $\Gamma_{\ell_0}(T)$ is the set of lines other than $\ell_0$ through the vertices of $\ell_0$ that lie on a line of $T\setminus\{\ell_0\}$.

\begin{lemma}\label{lem:visible-lines}
Let $T$ be a visible set of lines.
\begin{enumerate}[(a)]
 \item\label{it:restrict} If $x_0$ is a singleton, then $T\cap\mathcal L(x_0)$ is visible.
 \item\label{it:spread} If $\ell_0$ is a visible line, then $\Gamma_{\ell_0}(T)$ is visible.
\end{enumerate}
\end{lemma}

\begin{proof}
(a) The set $T\cap\mathcal L(x_0)$ is readable, as $T$ is visible. Let $x_1\ne x_0$ be a singleton. Then $T\cap\mathcal L(x_0)\cap\mathcal L(x_1)$ is empty or consists of the line through $x_0$ and $x_1$, which is visible by Lemma~\ref{lem:observation}; it is readable in either case.

(b) Write $\Gamma=\Gamma_{\ell_0}$, and let $F$ be the set of vertices of $\ell_0$ that lie on a line of $T\setminus\{\ell_0\}$. A vertex $v$ of $\ell_0$ lies on $|T\cap\mathcal L(v)|-\one[\ell_0\in T]$ lines of $T\setminus\{\ell_0\}$; as $T$ is readable and $\ell_0$ is visible, $F$ is visible. Let $v$ be a vertex. If $v\in\ell_0$, then $v$ lies on $m-1$ lines of $\Gamma(T)$ if $v\in F$, and on none otherwise. If $v\notin\ell_0$, then by~\ref{it:G1}, every neighbour of $v$ on $\ell_0$ lies on exactly one line through $v$, and every line through $v$ meets $\ell_0$ in at most one vertex; so $v$ lies on $|N(v)\cap F|$ lines of $\Gamma(T)$. In both cases the colour of $v$ determines this number. So $\Gamma(T)$ is readable.

Let $x_0$ be a singleton. If $x_0\in\ell_0$, then $\Gamma(T)\cap\mathcal L(x_0)$ is $\mathcal L(x_0)\setminus\{\ell_0\}$ or empty, and readable in either case. If $x_0\notin\ell_0$, then $\Gamma(T)\cap\mathcal L(x_0)$ is the set of lines through $x_0$ that meet the visible set $N(x_0)\cap F$, which has at most $m$ vertices by~\ref{it:G1}; so it is readable by Lemma~\ref{lem:observation}.
\end{proof}

\subsection{One random edge per step}\label{sec:edge-step}

We now apply the progress lemma to lists of lines. Let $(x,y)$ be an undistinguished pair of a stable colouring $\chi$. A \emph{list} for a line $\ell$ is a set $S$ of lines with $\ell\notin S$ that meets every set of lines that is visible in $\chi'$ and contains $\ell$, for every stable colouring $\chi'\preceq\chi$ with $\chi'(x)=\chi'(y)$. This is the definition of Section~\ref{sec:lists}, in its second form, with lines in place of vertices. Weights, labels, relations and the list rules are defined as in Section~\ref{sec:progress}, again with lines in place of vertices, and we track all lines. Lemma~\ref{lem:progress} and Corollary~\ref{cor:progress} hold for lists of lines, with the same proofs: these use only that there are at most $n$ lines, that lists are nonempty, here as $\mathcal L$ is visible, and that a list remains a list with respect to every stable colouring $\chi''\preceq\chi$ with $\chi''(x)=\chi''(y)$.

\begin{lemma}\label{lem:line-weights}
Every undistinguished pair of a stable colouring has weight at least $1$.
\end{lemma}

\begin{proof}
Let $(x,y)$ be an undistinguished pair of $\chi$. By~\ref{it:G1}, $x$ and $y$ lie on at most one common line, so $\mathcal L(x)\setminus\mathcal L(y)$ and $\mathcal L(y)\setminus\mathcal L(x)$ have the same number of elements, which is positive. Let $\ell\in\mathcal L(x)\setminus\mathcal L(y)$, and let $\chi'\preceq\chi$ be stable with $\chi'(x)=\chi'(y)$. Every set $T$ of lines that is visible in $\chi'$ contains as many lines through $x$ as through $y$, and hence as many lines of $\mathcal L(x)\setminus\mathcal L(y)$ as of $\mathcal L(y)\setminus\mathcal L(x)$. So if $\ell\in T$, then $T$ meets $\mathcal L(y)\setminus\mathcal L(x)$. Thus $\mathcal L(y)\setminus\mathcal L(x)$ is a list for $\ell$, and the lines of $\mathcal L(x)\setminus\mathcal L(y)$ have total weight at least $1$.
\end{proof}

Our random tuple is a uniformly random ordered edge $(x_0,x_1)$. By~\ref{it:G1} and~\ref{it:G2}, it lies on exactly one line $\ell_0$, and every line contains $t(t-1)$ ordered edges; so $\ell_0$ is a uniformly random line, and $x_0$ is a uniformly random vertex. After individualising $x_0$ and $x_1$, the line $\ell_0$ is visible by Lemma~\ref{lem:observation}. The set $\mathcal L(x_0)$ acts like a random set of lines: it contains a given line with probability $t/n$, and two given lines with probability at most $1/n$. So we give every line through $x_0$ the label $t$, which makes the expected label $t^2/n$, about $1$. The relation $\Gamma_{\ell_0}$ passes lists on between the lines through a common vertex of $\ell_0$.

\begin{lemma}\label{lem:edge-rules}
The random edge $(x_0,x_1)$, with the labels $\rho=t\one_{\mathcal L(x_0)}$ and the relation $\Gamma_{\ell_0}$, obeys the list rules with $D=m-1$.
\end{lemma}

\begin{proof}
Write $\Gamma=\Gamma_{\ell_0}$. The relation $\Gamma$ is symmetric, and every nonempty $\Gamma(\ell)$ is $\mathcal L(v)\setminus\{\ell_0\}$ for the common vertex $v$ of $\ell$ and $\ell_0$, so it contains $\ell$ and has $m-1$ elements. Let $\bar v$ be a tuple, let $(x,y)$ be undistinguished in both $\chi_{\bar v}$ and $\chi_{\bar vx_0x_1}$, and let $S$ be a list for a line $\ell$ with respect to $\chi_{\bar v}$. Let $\chi'\preceq\chi_{\bar vx_0x_1}$ be stable with $\chi'(x)=\chi'(y)$. Then $\chi'\preceq\chi_{\bar v}$, the vertex $x_0$ is a singleton of $\chi'$, and $\ell_0$ is visible in $\chi'$.

We show restriction. Let $\rho_\ell>0$, that is, $x_0\in\ell$; the lines of $S$ with the label $\rho_\ell$ form the set $S\cap\mathcal L(x_0)$. Let $T$ be a set of lines that is visible in $\chi'$ and contains $\ell$. By Lemma~\ref{lem:visible-lines}\ref{it:restrict}, $T\cap\mathcal L(x_0)$ is visible in $\chi'$, and it contains $\ell$. So $S$ meets $T\cap\mathcal L(x_0)$, that is, $S\cap\mathcal L(x_0)$ meets $T$.

We show transfer. Let $\ell'\in\Gamma(\ell)\setminus\Gamma(S)$, and let $T$ be a set of lines that is visible in $\chi'$ and contains $\ell'$. By Lemma~\ref{lem:visible-lines}\ref{it:spread}, $\Gamma(T)$ is visible in $\chi'$, and it contains $\ell$, as $\Gamma$ is symmetric. So $S$ contains a line $\ell_1\in\Gamma(T)$, that is, $\ell_1$ is related to a line $\ell_2\in T$. Then $\ell_2\in\Gamma(\ell_1)\subseteq\Gamma(S)$, so $\Gamma(S)$ meets $T$. As $\ell'\notin\Gamma(S)$, the set $\Gamma(S)$ is a list for $\ell'$.
\end{proof}

All that remains is to check the hypotheses of the progress lemma; they hold with constant parameters.

\begin{proposition}\label{prop:geometric}
If $\lambda>3m\mu$ and $m\ge3$, then there is a tuple $\bar v$ of $O(\log n)$ vertices such that $\chi_{\bar v}$ is discrete.
\end{proposition}

\begin{proof}
We verify the hypotheses of Lemma~\ref{lem:progress} for the random edge of Lemma~\ref{lem:edge-rules}, with the constant $3$ in place of $B$ and with $\eta=1/t$. Every undistinguished pair has weight at least $1\ge1/3$ by Lemma~\ref{lem:line-weights}. The positive label $t$ is at least $4\cdot3$, as $t>2m^2+2$. Recall that $n=|\mathcal L|t/m$ and $(m-1)t\le|\mathcal L|\le mt$, so $1\le t^2/n=mt/|\mathcal L|\le m/(m-1)\le3/2$. Let $\ell\ne\ell'$ be lines. Then
\[
 \E\rho_\ell=\frac{t^2}n\ge1,\qquad \eta\,\E\rho_\ell^2=\frac1t\cdot t\,\E\rho_\ell\le\frac32,\qquad \E[\rho_\ell\rho_{\ell'}]\le\frac{t^2}n\le\frac32,
\]
where the last bound holds as $\ell$ and $\ell'$ have at most one common vertex. The set $\Gamma_{\ell_0}(\ell)\setminus\{\ell\}$ has $m-2$ elements if $\ell_0\ne\ell$ meets $\ell$, and is empty otherwise. There are $(m-1)t$ lines $\ell_0\ne\ell$ that meet $\ell$, and $\ell_0$ is a uniformly random line, so
\[
 \E|\Gamma_{\ell_0}(\ell)\setminus\{\ell\}|=\frac{(m-1)(m-2)t}{|\mathcal L|}\ge\frac{m-1}3=\frac D3,
\]
as $|\mathcal L|\le mt\le3(m-2)t$ for $m\ge3$. Finally, $\Gamma_{\ell_0}(\ell)$ and $\Gamma_{\ell_0}(\ell')$ are disjoint unless $\ell_0\ne\ell,\ell'$ and $\ell$, $\ell'$ and $\ell_0$ pass through a common vertex; there are at most $m-2$ such lines $\ell_0$, and then the intersection has $m-1$ elements. As $(m-2)t\le|\mathcal L|$, we obtain
\[
 \E|\Gamma_{\ell_0}(\ell)\cap\Gamma_{\ell_0}(\ell')|\le\frac{(m-2)(m-1)}{|\mathcal L|}\le\frac{m-1}t=\eta D .
\]
Corollary~\ref{cor:progress}, for lists of lines, with $B=3$ and $k=2$ gives a tuple of $O(\log n)$ vertices.
\end{proof}

\section{The pair criterion}\label{sec:nongeometric}

In this section and the next two we prove the following theorem. Together with Propositions~\ref{prop:lattice} and~\ref{prop:geometric}, it gives the upper bounds (Section~\ref{sec:proof}).

\begin{theorem}\label{thm:nongeometric}
Let $G$ be a primitive strongly regular graph of order $n\ge2$ with $d\le(n-1)/2$ and $\lambda\le3m\mu$. Then there is a tuple $\bar v$ of $O(\log n)$ vertices such that $\chi_{\bar v}$ is discrete.
\end{theorem}

Throughout Sections~\ref{sec:nongeometric}--\ref{sec:averaging}, $G$ is as in Theorem~\ref{thm:nongeometric}, with adjacency matrix $A$ and random-walk matrix $P=A/d$, and we put
\[
 p=\frac dn,\qquad r=\frac\lambda\mu ;
\]
so $p\le1/2$, and two adjacent vertices have $r$ times as many common neighbours as two non-adjacent ones.

We use lists of vertices, as in Section~\ref{sec:progress}. A random tuple makes a nonnegative function $f$ visible, for instance a multiple of the indicator function of the common neighbourhood of the individualised vertices; then $Pf$ is visible as well, and we use it as the labels. Restriction holds as labels are visible, and lists are passed on along closed neighbourhoods. In Section~\ref{sec:pair-criterion} we show that the hypotheses of Lemma~\ref{lem:progress} then reduce to one estimate: the labels of two distinct vertices must have a bounded expected product.

What does this estimate ask for? If $f$ is concentrated on a single uniformly random vertex, then the expected product of the labels of $x$ and $y$ is $|N(x)\cap N(y)|/(np^2)$, which is about $r$ if $x$ and $y$ are adjacent. If $r$ is bounded, this is good enough (Section~\ref{sec:small-r}). Otherwise $f$ must be spread over about $r$ vertices, but over many fewer than $1/p$ vertices, as positive labels must be large. We obtain such sets from common neighbourhoods of a few random vertices. Which construction works depends on one number $M$, the expected number of ways to choose a second vertex in a common neighbourhood that is weighted by its size (Section~\ref{sec:parameters}; Figure~\ref{fig:cases}). If $M$ is large, we mark two vertices of a common neighbourhood; the marked set either grows to the right size, or it is dense, and its density forces the graph to contain many large cliques, which we cut down to the right size (Section~\ref{sec:two-marks}). If $M$ is small, we mark one vertex next to a random edge and average the resulting function six times (Section~\ref{sec:averaging}).

\subsection{Densities and the criterion}\label{sec:pair-criterion}

A \emph{density} is a function $f\ge0$ on $V(G)$ with $\langle f\rangle=1$. We use random densities $f$ that are drawn together with a random tuple $\bar u$ and are always visible in $\chi_{\bar u}$. For example, if $X$ is a random nonempty set of size $s$ that is always visible in $\chi_{\bar u}$, then so is the density
\[
 f_X=\frac ns\,\one_X,\qquad\text{with}\qquad(Pf_X)_x=\frac{|N(x)\cap X|}{ps}.
\]
Positive values of $Pf$ are large if positive values of $f$ are large, that is, if $X$ is small. We call $Pf$ the \emph{neighbour average} of $f$. For $Q\ge1$, a random density $f$ satisfies the \emph{pair criterion with $Q$} if for all vertices $x\ne y$
\begin{equation}\label{eq:pairs}
 f_x\ge256Qd\quad\text{whenever }f_x>0,\qquad\text{and}\qquad\E\bigl[(Pf)_x(Pf)_y\bigr]\le Q .
\end{equation}

\begin{proposition}[Pair criterion]\label{prop:pairs}
Let $\bar u$ be a random tuple with at most $k$ entries, and let $f$ be a random density that is always visible in $\chi_{\bar u}$ and satisfies the pair criterion with $Q$. Then there is a tuple $\bar v$ of $O(kQ^4\log(Qn))$ vertices such that $\chi_{\bar v}$ is discrete.
\end{proposition}

\begin{proof}
We apply Corollary~\ref{cor:progress} with $B=256Q$. Let $g=Pf$. The labels are $\rho=4g$, and $\Gamma$ relates two vertices if they are equal or adjacent, so $\Gamma(u)=N[u]$ and $D=d+1$. We track the set $R$ of vertices $u$ with $\E g_u\ge1/4$, and we put $\eta=(\lambda+\mu+2)/d$.

The random tuple $\bar u$ obeys the list rules. Let $\bar v$ be a tuple, let $(x,y)$ be undistinguished in both $\chi_{\bar v}$ and $\chi_{\bar v\bar u}$, and let $S$ be a list for a vertex $u$ with respect to $\chi_{\bar v}$. Let $\chi'\preceq\chi_{\bar v\bar u}$ be stable with $\chi'(x)=\chi'(y)$. Then $\chi'\preceq\chi_{\bar v}$, so $S$ contains a vertex $u'$ with $\chi'(u')=\chi'(u)$. As $\chi'\preceq\chi_{\bar u}$ is stable and $f$ is visible in $\chi_{\bar u}$, the function $g$ is visible in $\chi'$; hence $g_{u'}=g_u$, and restriction holds. For transfer, let $w\in N[u]\setminus N[S]$. As $\chi'$ is stable and $\chi'(u')=\chi'(u)$, the sets $N[u']$ and $N[u]$ contain equally many vertices of colour $\chi'(w)$; so $N[u']\subseteq N[S]$ contains such a vertex. As $w\notin N[S]$, the set $N[S]$ is a list for $w$.

We derive some bounds. As some $f_x$ is positive and at most $n$, we have $256Qd\le n$, that is, $p\le1/(256Q)$. By~\eqref{eq:mu-upper}, $1\le\mu\le2dp$, so $1/d\le2p$ and $d\ge2$. Every $g_u$ is at most $n/d=1/p\le n/2$, and every positive $g_u$ is at least $256Q$, as it is at least $f_w/d$ for some neighbour $w$ of $u$ with $f_w>0$. As $\sum_yg_y=n$, we have $\sum_{y\ne u}g_ug_y=g_u(n-g_u)\ge ng_u/2$, and taking expectations gives $\E g_u\le2Q$. Moreover, $\sum_{w\in N(u)}g_w=\sum_vf_v|N(u)\cap N(v)|/d\ge\lambda g_u$, as every neighbour $v$ of $u$ has $\lambda$ common neighbours with $u$. Multiplying by $g_u$ and taking expectations gives $\lambda\E g_u^2\le dQ$. To sum up, for every vertex $u$,
\begin{equation}\label{eq:g-bounds}
 \E g_u\le2Q,\qquad p\,\E g_u^2\le\E g_u,\qquad256Q\lambda\,\E g_u\le\lambda\,\E g_u^2\le dQ .
\end{equation}
As $\langle\E g\rangle=1$, some $\E g_u$ is at least $1$, so $\lambda/d\le1/256$ by~\eqref{eq:g-bounds}. By~\eqref{eq:A2}, $n\mu=d^2-d(\lambda-\mu)-(d-\mu)\ge d^2(1-\lambda/d-1/d)$, and $1/d\le2p\le2/256$; so $\mu\ge(1-3/256)dp$.

Every undistinguished pair has weight at least $1/B$, and every vertex has at least $D/B$ tracked neighbours. Let $x\ne y$ be vertices. Counting $\sum_{u\in N(x)}g_u=\sum_vf_v|N(x)\cap N(v)|/d$ by the contributions of $x$, of its neighbours and of the other vertices gives
\[
 \sum_{u\in N(x)}g_u\ge f_x+\frac\mu d\bigl(n-f_x-dg_x\bigr)\ge\mu\Bigl(\frac1p-g_x\Bigr),
\]
so $\sum_{u\in N(x)}\E g_u\ge(1-3/256)d(1-2Qp)\ge3d/4$. The set $N(x)\cap N[y]$ has at most $\lambda+1$ or $\mu+1$ elements. By~\eqref{eq:g-bounds}, each element $u$ contributes $\E g_u\le\min\{2Q,d/(256\lambda)\}$, so these elements contribute at most $d/256+(\mu+1)2Q\le d/256+8dpQ\le d/8$, as $\mu+1\le4dp$. The untracked neighbours of $x$ contribute less than $d/4$. So the tracked neighbours of $x$ outside $N[y]$ contribute at least $3d/8$, and as each contributes at most $2Q$, there are at least $3d/(16Q)\ge d/(8Q)\ge D/B$ of them. If $(x,y)$ is an undistinguished pair of a stable colouring, then $N(y)$ is a list for each of them, as in Section~\ref{sec:lists}; so the pair has weight at least $(d/(8Q))\cdot(1/d)\ge1/B$.

We check the remaining hypotheses of Lemma~\ref{lem:progress}. Positive labels are at least $4\cdot256Q=4B$. For a tracked vertex $u$ and a vertex $v\ne u$, we have $\E\rho_u=4\E g_u\ge1$ and $\E[\rho_u\rho_v]\le16Q\le B$. By~\eqref{eq:g-bounds}, $(\lambda/d)\E g_u^2\le Q$ and $((\mu+2)/d)\E g_u^2\le(6dp/d)\E g_u/p\le12Q$, so $\eta\E\rho_u^2\le16\cdot13Q\le B$. Finally, $|N[u]\cap N[v]|\le\max\{\lambda,\mu\}+2\le\eta d\le\eta D$. Corollary~\ref{cor:progress} now gives the tuple $\bar v$.
\end{proof}

\subsection{Bounded \texorpdfstring{$r$}{r}: a single random vertex}\label{sec:small-r}

\begin{lemma}\label{lem:small-r}
Let $R\ge1$. If $r<R$, then there is a tuple $\bar v$ of $O(R^4\log n)$ vertices such that $\chi_{\bar v}$ is discrete.
\end{lemma}

\begin{proof}
Babai's argument~\cite{Bab80} gives a set $S$ of $O((n/d)\log n)$ vertices such that the sets $N(x)\cap S$ are pairwise distinct for $x\notin S$. Thus individualising $S$ yields a discrete colouring after one round of colour refinement. If $n\le512Rd$, this takes only $O(R\log n)$ individualisations.

Suppose now that $n>512Rd$ and put $Q=2R$. For a uniformly random vertex $u$, the density $f=f_{\{u\}}=n\one_{\{u\}}$ is visible in $\chi_{(u)}$, and its positive value is $n>256Qd$. For distinct vertices $x$ and $y$, we have
\[
 \E[(Pf)_x(Pf)_y]=\frac{|N(x)\cap N(y)|}{np^2}
 \le\frac{\max\{\lambda,\mu\}}{dp}\le\frac{R\mu}{dp}\le 2R=Q
\]
by~\eqref{eq:mu-upper}. Proposition~\ref{prop:pairs} with $k=1$ now gives the required tuple of $O(R^4\log(Rn))=O(R^4\log n)$ vertices, since $R<n$.
\end{proof}

\subsection{Large \texorpdfstring{$r$}{r}: constants and parameters}\label{sec:parameters}

From now on until the end of Section~\ref{sec:averaging}, we assume that $r\ge r_0$, where we fix three constants
\[
 0<\frac1{r_0}\ll\eps\ll c\ll1:
\]
$c$ is a sufficiently small absolute constant, $\eps$ is sufficiently small in terms of $c$, and $r_0$ is sufficiently large in terms of $\eps$. The constants hidden in $O(\cdot)$, $\Omega(\cdot)$ and $\Theta(\cdot)$ are absolute constants that do not depend on $c$, $\eps$ and $r_0$. Each inequality between these quantities that we use holds by the choice of $c$, $\eps$ and $r_0$, and we justify it by saying that $c$ or $\eps$ is small, or that $r$ is large. As $c$, $\eps$ and $r_0$ are fixed, a bound such as $\eps^{-O(1)}$ is an absolute constant, too.

We call a random tuple $\bar u$ \emph{good} if it has $O(1)$ entries and some random density that is always visible in $\chi_{\bar u}$ satisfies the pair criterion with some $Q\le\eps^{-O(1)}$. By Proposition~\ref{prop:pairs}, a good random tuple yields a tuple $\bar v$ of $O(\log n)$ vertices such that $\chi_{\bar v}$ is discrete; so it remains to find a good random tuple. The following estimates are the only facts about the parameters that we use.

\begin{lemma}\label{lem:parameters}
If $r\ge r_0$, then $\lambda>\mu$, the number $m\ge2$ is an integer, and
\begin{equation}\label{eq:parameters}
\begin{gathered}
 \mu\le dp\le2\mu,\qquad\frac1d\le p,\qquad\frac\lambda d\le rp,\\
 \frac\lambda d=O\Bigl(\frac1r\Bigr),\qquad mp=O\Bigl(\frac1r\Bigr),\qquad pr^2=O(1),\qquad dp^5=O\Bigl(\frac1{r^4}\Bigr).
\end{gathered}
\end{equation}
\end{lemma}

\begin{proof}
As $r>1$, we have $\lambda>\mu$, so $m\ge2$ is an integer by Lemma~\ref{lem:srg-basic}\ref{it:integral}; moreover $d\ge\lambda\ge r$. By~\eqref{eq:eigen}, $\theta=\lambda-\mu+m$ and $d=\mu+m\theta\ge m(\lambda-\mu)$, and $r\le3m$ as $\lambda\le3m\mu$. So $\lambda/d\le r/(m(r-1))\le3/(r-1)$. By~\eqref{eq:A2}, $n\mu=d^2-d(\lambda-\mu)-(d-\mu)$, which lies between $d^2(1-\lambda/d-1/d)$ and $d^2$; as $\lambda/d+1/d=O(1/r)\le1/2$, this gives $\mu\le dp\le2\mu$, and then $\lambda/d=r\mu/d\le rp$. As $\mu\ge1$, \eqref{eq:A2} also gives $n\le1+d+d(d-1-\lambda)\le d^2$, so $1/d\le p$. Next, $mp\le2m\mu/d=2m\lambda/(rd)\le2/(r-1)$, and as $m\ge r/3$, we get $pr^2\le3mpr=O(1)$. Finally, Theorem~\ref{thm:neumaier} gives $\mu\le2m^4$, so $dp^5\le2\mu p^4\le4(mp)^4=O(r^{-4})$.
\end{proof}

In particular, two distinct vertices have at most $\mu\le dp=p^2n$ common neighbours if they are non-adjacent, and at most $\lambda=r\mu\le rp^2n$ if they are adjacent. Hence for distinct vertices $x$ and $y$,
\begin{equation}\label{eq:walks}
 (P^2)_{xy}\le\frac{r^{A_{xy}}}n,\qquad(PAP)_{xy}=O(p),\qquad(PAP)_{xx}=\frac\lambda d\le rp ;
\end{equation}
indeed, $(P^2)_{xy}=|N(x)\cap N(y)|/d^2$, and by Lemma~\ref{lem:srg-basic}\ref{it:walks}, $(PAP)_{xy}=(A^3)_{xy}/d^2\le1/d+(\lambda/d)^2+\mu/d\le2p+r^2p^2=O(p)$, and $(A^3)_{xx}=d\lambda$.

How large should a set be? Let $u_1,\ldots,u_h$ be independent uniformly random vertices, let $X=N(u_1)\cap\cdots\cap N(u_h)$, and let $s=|X|$; then $\E s=np^h$. As positive labels must be large, $ps$ must be small. We let $h$ be the least integer $h\ge2$ with $dp^h\le\eps^2$. As $dp^5=O(r^{-4})\le\eps^2$, as $r$ is large, we have $2\le h\le5$, and
\begin{equation}\label{eq:h}
 \eps^2\le np^h\le\frac{\eps^2}p .
\end{equation}
The upper bound holds as $np^h=dp^h/p$. For the lower bound, if $h=2$, then $np^2=dp\ge\mu\ge1$, and if $h\ge3$, then $np^h=dp^{h-1}>\eps^2$ by the choice of $h$.

A common neighbourhood that is too small cannot be used, and a common neighbourhood favours edges: it contains two given adjacent vertices with probability $(\lambda/n)^h$, which is $r^h$ times the probability for two given non-adjacent vertices. One number measures both effects. Weight every outcome by $s$, and choose a vertex of $X$ uniformly. Then the expected number of ways to choose a second, different vertex of $X$ is
\[
 M=\frac{\E[s(s-1)]}{\E s}=\frac{nd\lambda^h+n(n-d-1)\mu^h}{n^h\cdot np^h}=d\Bigl(\frac\lambda d\Bigr)^h+(n-d-1)\Bigl(\frac\mu d\Bigr)^h,
\]
where the numerator counts the ordered pairs of distinct vertices of $X$, split into edges and non-edges, as $\Pr(x,y\in X)=(|N(x)\cap N(y)|/n)^h$.

\begin{lemma}\label{lem:M}
If $r\ge r_0$, then
\begin{equation}\label{eq:M}
 \Omega\bigl(np^h(1+pr^h)\bigr)\le M\le np^h(1+pr^h).
\end{equation}
\end{lemma}

\begin{proof}
We have $\lambda/d=r\mu/d$, and $p/2\le\mu/d\le p$ by~\eqref{eq:parameters}. As $dp^h=np^h\cdot p$, the first term of $M$ lies between $2^{-h}np^h\cdot pr^h$ and $np^h\cdot pr^h$. As $n/4\le(n-1)/2\le n-d-1\le n$, the second term lies between $2^{-h-2}np^h$ and $np^h$. As $h\le5$, the lemma follows.
\end{proof}

If $M\ge r^{1/10}$, we mark two vertices of a common neighbourhood (Section~\ref{sec:two-marks}); if $M<r^{1/10}$, we mark one (Section~\ref{sec:averaging}). The marks are not individualised: they only change the probabilities of the individualised vertices.

\section{Two marks: growing and cutting sets}\label{sec:two-marks}

In this section, $r\ge r_0$ and $M\ge r^{1/10}$, and we find a good random tuple (Proposition~\ref{prop:two-marks}). It consists of $h$ random vertices, and we mark two vertices of their common neighbourhood; this weights the common neighbourhood by its number of ordered pairs, which favours large sets. Either the marked set often has a size that we can work with, or it is dense (Section~\ref{sec:marks}). In the first case, we use the set directly or let it grow (Section~\ref{sec:growth}). In the second case, we shrink it by individualising vertices that have few neighbours in it (Section~\ref{sec:reduction}). If this is impossible, a walk count together with the least eigenvalue shows that most edges lie on large cliques (Section~\ref{sec:lines}), and cutting such a clique with one or two random neighbourhoods gives the set we need (Section~\ref{sec:cuts}). All these sets are \emph{spread}, a notion that we introduce first.

\subsection{Spread sets}\label{sec:spread}

A random set $X$ that is visible in $\chi_{\bar u}$ gives labels $Pf_X$, and by the pair criterion we must bound $\E[(Pf_X)_x(Pf_X)_y]$. The neighbour averages mix the values of $f_X$ at different vertices, so we control $\E[(f_X)_z(f_X)_w]$ for every pair $(z,w)$. As only $nd$ of the $n^2$ ordered pairs are edges, edges may get a larger bound.

\begin{definition}\label{def:spread}
Let $K\ge1$. A random set $X$ of size $s$, drawn together with a random tuple $\bar u$, is \emph{$K$-spread} if it is always visible in $\chi_{\bar u}$, if always $s\ge2$, and if for all distinct vertices $x,y$
\[
 \E\Bigl[\frac{n^2\one[x,y\in X]}{s^2}\Bigr]\le
 \begin{cases}K/p&\text{if $x$ and $y$ are adjacent},\\ K&\text{otherwise.}\end{cases}
\]
\end{definition}

Conditioning a $K$-spread set on an event of probability at least $q$ gives a $(K/q)$-spread set.

\begin{lemma}\label{lem:spread-pairs}
Let $X$ be a $K$-spread set with $s\ge\sigma\ge1$ on every outcome, and let $f=f_X$. Then for all vertices $x\ne y$,
\[
 \E f_x\le4K\qquad\text{and}\qquad\E\bigl[(Pf)_x(Pf)_y\bigr]=O\Bigl(K\Bigl(1+\frac r\sigma A_{xy}\Bigr)\Bigr).
\]
\end{lemma}

\begin{proof}
As $f_x\le n/s\le n/2$ and $\sum_zf_z=n$, we have $nf_x/2\le f_x(n-f_x)=\sum_{z\ne x}f_xf_z$. As $f_xf_z=n^2\one[x,z\in X]/s^2$, taking expectations gives $n\E f_x/2\le dK/p+nK=2nK$. Moreover $f_x^2\le f_xn/\sigma$, so $\E f_x^2\le4Kn/\sigma$. Now $(Pf)_x(Pf)_y=\sum_{z,w}P_{xz}P_{yw}f_zf_w$. By~\eqref{eq:walks}, the terms with $z=w$ have expectation at most $(4Kn/\sigma)(P^2)_{xy}\le4Kr^{A_{xy}}/\sigma$, and the terms with $z\ne w$ have expectation at most $K\sum_{z,w}P_{xz}P_{yw}(1+A_{zw}/p)=K(1+(PAP)_{xy}/p)=O(K)$. As $\sigma\ge1$, the lemma follows.
\end{proof}

A spread set yields a density for the pair criterion if it has the right size: at least about $r$ elements, so that edges do not dominate, and much fewer than $1/p$, so that positive labels are large.

\begin{lemma}[Set lemma]\label{lem:set}
There is an absolute constant $C$ with the following property. Let $0<a\le1$ and $K\ge1$, and let $X$ be a $K$-spread set with
\[
 ar\le s\qquad\text{and}\qquad ps\le\frac a{CK}
\]
on every outcome. Then the density $f_X$, which is visible in $\chi_{\bar u}$, satisfies the pair criterion with some $Q=O(K/a)$.
\end{lemma}

\begin{proof}
Apply Lemma~\ref{lem:spread-pairs} with $\sigma=\max\{1,ar\}$. As $r/\sigma\le1/a$, it gives $\E[(Pf_X)_x(Pf_X)_y]\le Q$ for some $Q\ge1$ with $Q=O(K/a)$. The positive values of $f_X/d$ are $1/(ps)\ge CK/a$, which is at least $256Q$ if $C$ is large enough.
\end{proof}

In the rest of this section, $C$ is the constant of the set lemma.

\subsection{Two marks}\label{sec:marks}

Our constructions often weight a random set by its number of ordered pairs and then choose two \emph{marks} in it; such a set automatically satisfies spread bounds. Let $X$ be a random set of size $s$, drawn together with a random tuple, with $\E[s(s-1)]>0$. The \emph{marked law} reweights the outcomes by $s(s-1)/\E[s(s-1)]$, and then chooses an ordered pair of distinct vertices of $X$ uniformly, the \emph{marks}. We write $\Pr'$ and $\E'$ for it, and $\Pr$ and $\E$ for the original law.

\begin{lemma}\label{lem:marks}
Under the marked law, $s\ge2$; for all distinct vertices $x,y$,
\[
 \E'\Bigl[\frac{n^2\one[x,y\in X]}{s^2}\Bigr]\le n^2 \Pr\nolimits' \bigl(\text{the marks are }(x,y)\bigr)=\frac{n^2\Pr(x,y\in X)}{\E[s(s-1)]},
\]
and for every $t>0$, $\Pr'(s<t)\le t\,\E s/\E[s(s-1)]$.
\end{lemma}

\begin{proof}
Given the outcome, the marks are $(x,y)$ with probability $\one[x,y\in X]/(s(s-1))$. Taking the expectation under the marked law gives the equality, and the inequality holds as $s^2\ge s(s-1)$. Finally, $\Pr'(s<t)=\E[s(s-1)\one[s<t]]/\E[s(s-1)]$ and $s(s-1)\one[s<t]\le ts$.
\end{proof}

The \emph{two-mark tuple} consists of $h$ independent uniformly random vertices, drawn under the marked law of their common neighbourhood $X$; as in Section~\ref{sec:parameters}, $s=|X|$. Then $\E[s(s-1)]=M\E s$, and Lemma~\ref{lem:marks} gives $\Pr'(s<t)\le t/M$. Moreover $\Pr(x,y\in X)$ is $\lambda^h/n^h$ for an edge and $\mu^h/n^h$ for a non-edge, so Lemma~\ref{lem:marks} and the formula for $\E[s(s-1)]$ show that $X$ is $3$-spread under the marked law: the bound is $n^2/(nd)=1/p$ for edges and $n^2/(n(n-d-1))\le3$ for non-edges.

Weighting by $s(s-1)$ favours large sets, which is what we want. Either a constant fraction of the marked sets have a size that we can work with, or most of them are too large. In the second case, most marked pairs come from large sets, so they are typical pairs of the weighted law; and as an edge has $r^h$ times as many extensions to an $h$-tuple as a non-edge, most of them are edges.

\begin{lemma}[Two-mark lemma]\label{lem:two-marks}
Under the marked law, one of the following holds.
\begin{enumerate}[(a)]
 \item\label{it:tm-grow} The event $cM\le s\le\eps/p$ has probability at least $c^2$.
 \item\label{it:tm-dense} $pr^h\ge1/(4c)$, and the event $\{ps\ge\eps,\ e(X)\ge s^2/2\}$ has probability at least $1/2$.
\end{enumerate}
\end{lemma}

\begin{proof}
As $r$ is large, $cM\ge cr^{1/10}\ge4$ and $p=O(r^{-2})\le\eps/2$. Let $\mathcal E$ be the event $cM\le s\le\eps/p$, and suppose that $\Pr'(\mathcal E)<c^2$, that is, $\E[s(s-1)\one_{\mathcal E}]<c^2M\E s$. We split $\E s$ into three parts. The outcomes with $s<cM$ contribute at most $cM$. On $\mathcal E$, we have $s\ge2$ and so $s-1\ge cM/2$; hence these outcomes contribute at most $\E[s(s-1)\one_{\mathcal E}]\cdot2/(cM)<2c\E s$. On the remaining outcomes, $ps>\eps$, so $s\ge2$ and $s-1>\eps/(2p)$; hence they contribute at most $(2p/\eps)\E[s(s-1)]=(2p/\eps)M\E s\le2\eps M$, as $p\E s=dp^h\le\eps^2$. Altogether $(1-2c)\E s\le(c+2\eps)M$, so $np^h=\E s\le2cM$, as $c$ and $\eps$ are small. By~\eqref{eq:M}, $np^h\le2cnp^h(1+pr^h)$, so $pr^h\ge1/(2c)-1\ge1/(4c)$.

Now we bound the events that~\ref{it:tm-dense} excludes. By Lemma~\ref{lem:marks}, $\Pr'(s<cM)\le c$. Under the marked law, an ordered pair of distinct vertices is the pair of marks with probability $\lambda^h/(n^h\E[s(s-1)])$ if it is an edge and $\mu^h/(n^h\E[s(s-1)])$ otherwise. As there are $nd$ ordered edges and fewer than $n^2$ ordered non-edges, the probability that the marks form a non-edge is at most $n^2\mu^h/(nd\lambda^h)=1/(pr^h)\le4c$ times the probability that they form an edge; so it is at most $4c$. If $s\ge4$ and $e(X)<s^2/2$, then more than $s^2/2-s\ge s(s-1)/3$ ordered pairs of distinct vertices of $X$ are non-edges, so given the outcome, the marks form a non-edge with probability at least $1/3$. Hence $\Pr'(s\ge4,\ e(X)<s^2/2)\le12c$. As $\Pr'(\mathcal E)<c^2$ and $cM\ge4$, the event in~\ref{it:tm-dense} fails with probability at most $c+c^2+12c<1/2$.
\end{proof}

If $M$ is almost as large as $r$, then case~\ref{it:tm-grow} is settled at once: the marked set already has the right size for the set lemma.

\begin{lemma}\label{lem:large-M}
In case~\ref{it:tm-grow} of Lemma~\ref{lem:two-marks}, if $M\ge\sqrt\eps\,r$, then there is a good random tuple.
\end{lemma}

\begin{proof}
Condition the two-mark tuple on $cM\le s\le\eps/p$. This gives a $(3/c^2)$-spread set $X$, drawn together with a random tuple of $h\le5$ entries, with $s\ge cM\ge c\sqrt\eps\,r$ and $ps\le\eps$. The set lemma applies with $a=c\sqrt\eps$ and $K=3/c^2$, as $\eps\le c^3\sqrt\eps/(3C)$ since $\eps$ is small; it gives $Q=O(c^{-3}\eps^{-1/2})\le\eps^{-1}$.
\end{proof}

\subsection{Growing a set}\label{sec:growth}

In case~\ref{it:tm-grow} of Lemma~\ref{lem:two-marks} with $M<\sqrt\eps\,r$, the conditioned two-mark tuple gives a spread set with at least $cM$ elements, and possibly far fewer than $r$. We let the set grow until it has $r$ elements.

How can a set grow? The neighbourhood of a set $S$ with fewer than $r$ elements has about $d|S|$ elements, which is too many. We intersect it with further neighbourhoods: with that of an independent copy of $S$, and with those of $h-2$ uniformly random vertices. This multiplies the size by about $np^h|S|$, and as two independent copies are as spread as one, spread is preserved up to a constant factor.

The sets that we obtain in this way do not have a prescribed size. Instead we obtain a set $X$ together with a target size $\Delta$, such that $|X|/\Delta$ has mean at least a constant and the spread inequalities hold with $\Delta$ in place of $|X|$. Reweighting the outcomes by $(|X|/\Delta)^2$ then cancels the difference between $|X|$ and $\Delta$.

\begin{lemma}[Selection lemma]\label{lem:selection}
Let $K\ge1$ and $0<a\le1$. Let $X$ be a random set, possibly empty, that is always visible in $\chi_{\bar u}$ for a random tuple $\bar u$, and let $\Delta\ge1$ be a random number drawn together with it, such that $a\Delta\ge8$ on every outcome with $X\ne\emptyset$, $\E[|X|/\Delta]\ge a$, and for all distinct vertices $x,y$
\[
 \E\Bigl[\frac{n^2\one[x,y\in X]}{\Delta^2}\Bigr]\le
 \begin{cases}K/p&\text{if $x$ and $y$ are adjacent},\\ K&\text{otherwise.}\end{cases}
\]
Then reweighting the outcomes gives a $(4K/a^2)$-spread set $X$ with $a\Delta/4\le|X|\le16K\Delta/a$ on every outcome.
\end{lemma}

\begin{proof}
Let $\omega=|X|/\Delta$. Summing the hypothesis over all ordered pairs of distinct vertices gives at most $nd\cdot K/(pn^2)+K=2K$, and the pairs with $x=y$ contribute $\E[|X|/\Delta^2]\le\E\omega$, as $\Delta\ge1$. So $\E\omega^2\le2K+\E\omega\le2K+(\E\omega^2)^{1/2}$, which gives $\E\omega^2\le4K$ as $K\ge1$. Let $\mathcal E$ be the event $a/4\le\omega\le16K/a$. Then $\E[\omega\one[\omega<a/4]]\le a/4$ and $\E[\omega\one[\omega>16K/a]]\le\E\omega^2\cdot a/(16K)\le a/4$, so $\E[\omega\one_{\mathcal E}]\ge a/2$, and by the Cauchy--Schwarz inequality $\E[\omega^2\one_{\mathcal E}]\ge a^2/4$. Reweight the outcomes by $\omega^2\one_{\mathcal E}/\E[\omega^2\one_{\mathcal E}]$. On the new outcomes, $X\ne\emptyset$ and so $|X|\ge a\Delta/4\ge2$, and as $\omega^2/|X|^2=1/\Delta^2$, for all distinct $x,y$ the new expectation of $n^2\one[x,y\in X]/|X|^2$ is at most $4/a^2$ times the old expectation of $n^2\one[x,y\in X]/\Delta^2$.
\end{proof}

\begin{lemma}\label{lem:grow-step}
Let $K\ge1$ and $\sigma\ge cM$, and let $S$ be a $K$-spread set, drawn together with a random tuple of at most $k$ entries, with $\sigma\le|S|<r$ on every outcome. Then there is an $O(K^2)$-spread set $S'$, drawn together with a random tuple of at most $2k+3$ entries, with
\[
 r^{1/20}\sigma\le|S'|\qquad\text{and}\qquad p|S'|=O\Bigl(\frac{K^2M}r\Bigr)
\]
on every outcome.
\end{lemma}

\begin{proof}
Let $j=1$ if $h=2$, and $j=2$ if $h\ge3$. Draw $j$ independent copies of $S$ and its random tuple, giving sets $S_1,\ldots,S_j$, and $h-j$ independent uniformly random vertices $u_{j+1},\ldots,u_h$, and put $S_i=\{u_i\}$ for $i>j$. Let
\[
 X=\bigcap_{i=1}^hN(S_i),\qquad\Delta=np^h\prod_{i=1}^h|S_i|,\qquad\text{so that}\qquad\frac{n\one_X}\Delta=\prod_{i=1}^h\frac{\one_{N(S_i)}}{p|S_i|}.
\]
The set $X$ is visible in $\chi_{\bar w}$ for the concatenation $\bar w$ of these random tuples and of $u_{j+1},\ldots,u_h$, which has at most $2k+3$ entries. We check the hypotheses of the selection lemma.

The numbers $|N(v)\cap S|$ sum to $d|S|$ over all vertices $v$, and their squares sum to $\sum_{z,w\in S}|N(z)\cap N(w)|\le d|S|+\lambda|S|^2$. By the Cauchy--Schwarz inequality, $|N(S)|\ge d|S|/(1+(\lambda/d)|S|)=\Omega(d|S|)$, as $(\lambda/d)|S|\le pr^2=O(1)$ by~\eqref{eq:parameters}. Hence $\E[|X|/\Delta]=\Omega(1)$: for a uniformly random vertex $u$, the factor $\one_{N(u)}/p$ has expectation $1$ at every vertex; for a copy of $S$, the expectation $\xi$ of $\one_{N(S)}/(p|S|)$ satisfies $\langle\xi\rangle=\E[|N(S)|/(d|S|)]=\Omega(1)$; so by independence, $\E[|X|/\Delta]$ is $\langle\xi\rangle$ if $j=1$, and $\langle\xi^2\rangle\ge\langle\xi\rangle^2$ if $j=2$.

Next we bound $\E[n^2\one[x,y\in X]/\Delta^2]$ for distinct vertices $x,y$; by independence, it is the product over $i$ of the expectations of $\one[x,y\in N(S_i)]/(p|S_i|)^2$. For a uniformly random vertex, this expectation is $n(P^2)_{xy}\le r^{A_{xy}}$, by~\eqref{eq:walks}. For a copy of $S$, it is at most $\E[(Pf_S)_x(Pf_S)_y]$, as $\one[x\in N(S)]\le|N(x)\cap S|$; by Lemma~\ref{lem:spread-pairs} and as $\sigma<r$, this is $O(K)$ for a non-edge and $O(Kr/\sigma)$ for an edge. As $j\le2$ and $h\le5$, the product is $O(K^2)$ for a non-edge and $O(K^2r^h/\sigma^j)$ for an edge.

We show that $\sigma^j\ge pr^h$, so that the bound for an edge is $O(K^2/p)$, and that $np^h\sigma^j\ge\eps^3r^{1/10}\sigma$. If $h=2$, then $\sigma\ge cM\ge cr^{1/10}\ge pr^2$, as $pr^2=O(1)$ and $r$ is large; and $np^2=\Omega(M)\ge\eps^3r^{1/10}$ by~\eqref{eq:M}. If $h\ge3$, then by~\eqref{eq:M} and~\eqref{eq:h}, $pr^h=O(M/(np^h))=O(M/\eps^2)\le(cM)^2\le\sigma^2$, as $M\ge r^{1/10}$ and $r$ is large; and $np^h\sigma\ge\eps^2cM\ge\eps^3r^{1/10}$.

By the selection lemma, with $O(K^2)$ in place of $K$ and with $a=\Omega(1)$, reweighting gives an $O(K^2)$-spread set $S'=X$ with $\Omega(\Delta)\le|S'|\le O(K^2\Delta)$; here $a\Delta\ge a\eps^3r^{1/10}\sigma\ge8$, as $r$ is large. As $\Delta\ge np^h\sigma^j\ge\eps^3r^{1/10}\sigma$ and $r$ is large, $|S'|\ge r^{1/20}\sigma$. Finally, $|S_i|<r$ for $i\le j$, and $j\le h-1$, so $p\Delta\le np^h\cdot pr^j\le np^h\cdot pr^h/r=O(M/r)$ by~\eqref{eq:M}; hence $p|S'|=O(K^2M/r)$.
\end{proof}

\begin{lemma}[Growth lemma]\label{lem:growth}
In case~\ref{it:tm-grow} of Lemma~\ref{lem:two-marks}, there is a good random tuple.
\end{lemma}

\begin{proof}
By Lemma~\ref{lem:large-M}, we may assume that $M<\sqrt\eps\,r$. For $i=1,2,\ldots$ we construct a $K_i$-spread set $S_i$, drawn together with a random tuple of $O(1)$ entries, such that on every outcome
\[
 r^{(i-1)/20}cM\le|S_i|\qquad\text{and}\qquad p|S_i|\le K_i\sqrt\eps .
\]
For $i=1$, we condition the two-mark tuple on $cM\le s\le\eps/p$; this gives a $K_1$-spread set $S_1=X$ with $K_1=3/c^2$, and $p|S_1|\le\eps\le K_1\sqrt\eps$. If $|S_i|\ge r$ with probability at least $1/2$, we condition on this event and stop. Otherwise we condition on $|S_i|<r$, which gives a $(2K_i)$-spread set, and apply Lemma~\ref{lem:grow-step} with $\sigma=r^{(i-1)/20}cM$. As $M<\sqrt\eps\,r$, this gives an $O(K_i^2)$-spread set $S_{i+1}$ with $p|S_{i+1}|=O(K_i^2\sqrt\eps)$; so we may take $K_{i+1}=O(K_i^2)$.

As $cM\ge1$, we have $|S_i|\ge r^{(i-1)/20}$, so we stop after at most $21$ rounds. Hence $K_i\le c^{-O(1)}$, and the random tuple has $O(1)$ entries, as each round replaces a number $k$ of entries by at most $2k+3$. On stopping, $S_i$ is $(2K_i)$-spread with $|S_i|\ge r$ and $p|S_i|\le K_i\sqrt\eps\le1/(2CK_i)$, as $\eps$ is small. So the set lemma applies with $a=1$, and it gives $Q=O(K_i)\le c^{-O(1)}\le\eps^{-1}$.
\end{proof}

\subsection{Shrinking a dense set}\label{sec:reduction}

In case~\ref{it:tm-dense} of Lemma~\ref{lem:two-marks}, we condition on the event $\{ps\ge\eps,\ e(X)\ge s^2/2\}$; then $X$ is $6$-spread, but too large for the set lemma. As $pr^h\ge1/(4c)>pr^2$, since $pr^2=O(1)$ and $c$ is small, we have $h\ge3$, so $dp^2>\eps^2$ by the choice of $h$, and $p\mu\ge dp^2/2\ge\eps^2/2$ by~\eqref{eq:parameters}.

How can we shrink a dense set $X$? Every ordered edge of $X$ has $\lambda$ common neighbours, so there are at least $\lambda e(X)\ge\lambda s^2/2$ pairs of an ordered edge of $X$ and a common neighbour $z$ of its ends. For a vertex $z$, the \emph{cut} $Y_z=X\cap N(z)$ is visible after individualising $z$. If many of these pairs have a \emph{small} cut, that is, one with $|Y_z|<s/\sqrt r$, we individualise such a $z$ and pass from $X$ to $Y_z$. Otherwise we stop; in Section~\ref{sec:lines} we show that then the graph contains many large cliques.

\begin{lemma}[Reduction lemma]\label{lem:reduction}
In case~\ref{it:tm-dense} of Lemma~\ref{lem:two-marks}, one of the following holds.
\begin{enumerate}[(a)]
 \item\label{it:red-done} There is a good random tuple.
 \item\label{it:red-stuck} There is a $K$-spread set $X$ of size $s$, for some $K=O(1)$, such that on every outcome
 \begin{equation}\label{eq:stuck}
  ps\ge\eps^2,\qquad e(X)\ge\frac{s^2}2,\qquad\sum_{z:\,|Y_z|<s/\sqrt r}|Y_z|(|Y_z|-1)\le\frac{\lambda s^2}{200}.
 \end{equation}
\end{enumerate}
\end{lemma}

\begin{proof}
We proceed in rounds $i=1,2,\ldots$. At the start of round $i$, we have a $K_i$-spread set $X$ of size $s$, drawn together with a random tuple of $h+i-1$ entries, such that $ps\ge b_i$ and $e(X)\ge s^2/2$ on every outcome, where $K_i=6\cdot1600^{i-1}$ and $b_i=\eps c^{i-1}$. For $i=1$, this is the conditioned two-mark tuple. We show at the end that we stop within $60$ rounds; so $K_i=O(1)$, and $b_i\ge\eps c^{59}\ge\eps^2$, as $\eps$ is small.

If the last inequality of~\eqref{eq:stuck} holds with probability at least $1/2$, we condition on it and stop with~\ref{it:red-stuck}. Otherwise we condition on its failure, which gives a $(2K_i)$-spread set; now on every outcome, the small cuts contain more than $\lambda s^2/200$ ordered pairs of distinct vertices in total. Given the outcome, we choose a small cut $Y=Y_z$ and two \emph{marks} in it, that is, we choose uniformly among all triples $(z,x_1,x_2)$ such that $Y_z$ is small and $x_1,x_2$ are distinct vertices of $Y_z$, and we append $z$ to the random tuple. Let $\tau=|Y|$; then $\tau\ge2$. As every ordered pair of distinct vertices of $X$ has at most $\lambda$ common neighbours $z$, it is the pair of marks with probability at most $200/s^2$, given the outcome. As the marks are uniform in $Y$ given $Y$, for all distinct $x,y$,
\[
 \E\Bigl[\frac{n^2\one[x,y\in Y]}{\tau^2}\Bigr]\le n^2\Pr\bigl(\text{the marks are }(x,y)\bigr)\le200\,\E\Bigl[\frac{n^2\one[x,y\in X]}{s^2}\Bigr],
\]
so $Y$ is $(400K_i)$-spread.

We keep $Y$ large and dense. Let $t=\sqrt c\,b_ir$; then $t\ge\sqrt c\,\eps^2r\ge4$, as $r$ is large. Given the outcome, the triples with $\tau<t$ number at most $t\sum_z|Y_z|=tds$, so they have probability at most $200td/(\lambda s)\le200t\,dp/(\lambda b_i)\le400t/(rb_i)=400\sqrt c\le1/16$, as $\lambda=r\mu\ge rdp/2$ and $c$ is small. Every ordered pair of non-adjacent vertices has at most $\mu$ common neighbours, so the marks form a non-edge with probability at most $\mu s^2/(\lambda s^2/200)=200/r$. If $\tau\ge4$ and $e(Y)<\tau^2/2$, then given $Y$ the marks form a non-edge with probability at least $1/3$, as in the proof of Lemma~\ref{lem:two-marks}. So the event $\{\tau\ge t,\ e(Y)\ge\tau^2/2\}$ has probability at least $1-1/16-600/r\ge1/2$, and conditioning on it gives an $(800K_i)$-spread set $Y$.

If $p\tau\le cb_i$ with probability at least $1/2$, we condition on this event, which gives a $(1600K_i)$-spread set, and stop with~\ref{it:red-done}: the set lemma applies with $a=\sqrt c\,b_i$, as $\tau\ge t=ar$ and $p\tau\le cb_i=\sqrt c\,a\le a/(1600CK_i)$, since $K_i=O(1)$ and $c$ is small; it gives $Q=O(1/(\sqrt c\,b_i))\le\eps^{-3}$. Otherwise we condition on $p\tau>cb_i$, which gives a $(1600K_i)$-spread set, and start round $i+1$ with $Y$ in place of $X$.

It remains to show that we stop within $60$ rounds. As $pr^h>1$ and $h\le5$, we have $p>r^{-5}$; and $dp^h\le1$ gives $n=d/p\le p^{-h-1}<r^{30}$. Every round divides the size of the set by more than $\sqrt r$, and the size stays at least $2$. So fewer than $60$ rounds are completed.
\end{proof}

\subsection{Lines}\label{sec:lines}

We show that case~\ref{it:red-stuck} of Lemma~\ref{lem:reduction} forces large cliques. A \emph{line} is a maximal clique with at least $3\lambda/4$ vertices. For an edge $xy$, let $\Lambda_{xy}=N(x)\cap N(y)$, a set of $\lambda$ vertices, and let $\Lambda'_{xy}$ be the set of vertices of $\Lambda_{xy}$ with more than $(\lambda+\mu)/2$ neighbours in $\Lambda_{xy}$. We call the ordered edge $(x,y)$ \emph{rich} if $e(\Lambda_{xy})\ge11\lambda^2/12$.

\begin{lemma}\label{lem:line-basics}
Let $xy$ be an edge.
\begin{enumerate}[(a)]
 \item\label{it:core} $\Lambda'_{xy}\cup\{x,y\}$ is a clique that contains every line through $x$ and $y$. So $x$ and $y$ lie on at most one common line, which is then visible after individualising $x$ and $y$.
 \item\label{it:two-lines} Two distinct lines meet in at most one vertex, and every line has at most $\lambda+2$ vertices.
 \item\label{it:rich-line} If $(x,y)$ is rich, then $\Lambda'_{xy}\cup\{x,y\}$ is a line.
\end{enumerate}
\end{lemma}

\begin{proof}
(a) Two vertices of $\Lambda'_{xy}$ have more than $2\cdot(\lambda+\mu)/2-\lambda=\mu$ common neighbours in $\Lambda_{xy}$, so they are adjacent; and $x$ and $y$ are adjacent to each other and to all of $\Lambda_{xy}$. Let $\ell$ be a line through $x$ and $y$. Then $\ell\setminus\{x,y\}\subseteq\Lambda_{xy}$, and every vertex of $\ell\setminus\{x,y\}$ has at least $|\ell|-3\ge3\lambda/4-3>(\lambda+\mu)/2$ neighbours in it, as $\lambda-2\mu\ge r-2>12$. So $\ell\subseteq\Lambda'_{xy}\cup\{x,y\}$, and as $\ell$ is a maximal clique, equality holds. After individualising $x$ and $y$, the sets $\Lambda_{xy}$ and $\Lambda'_{xy}$ are visible by Remark~\ref{rem:visible}.

(b) Two vertices of a line are adjacent, so by~(a), two lines that share two vertices are equal; and a clique containing $x$ and $y$ lies in $\{x,y\}\cup\Lambda_{xy}$.

(c) Every vertex of $\Lambda_{xy}$ has at most $\lambda$ neighbours in $\Lambda_{xy}$, and every vertex of $\Lambda_{xy}\setminus\Lambda'_{xy}$ has at most $(\lambda+\mu)/2\le\lambda-\lambda/3$ of them. So $\lambda^2-e(\Lambda_{xy})\ge|\Lambda_{xy}\setminus\Lambda'_{xy}|\lambda/3$, and as $(x,y)$ is rich, $|\Lambda_{xy}\setminus\Lambda'_{xy}|\le\lambda/4$. So the clique $C=\Lambda'_{xy}\cup\{x,y\}$ has more than $3\lambda/4$ vertices. A maximal clique containing $C$ is a line through $x$ and $y$, so it equals $C$ by~(a).
\end{proof}

How can a dense set force rich edges? Count the walks $x,z,w,y$ with $x,y\in X$ and $z,w$ outside small cuts. If $\{x,z,w,y\}$ is a clique, then $(z,w)$ is an ordered edge of $\Lambda_{xy}$. A walk count over one middle vertex is easy, and the least eigenvalue $-m$ turns it into a count over two adjacent middle vertices. The few walks that do not form cliques are those that the parameters forbid.

\begin{lemma}[Line lemma]\label{lem:lines}
In case~\ref{it:red-stuck} of Lemma~\ref{lem:reduction}, at least $nd/(4K)$ ordered edges are rich, where $K=O(1)$ is as in that case. Moreover $\lambda^2\le4n$ and $h=3$.
\end{lemma}

\begin{proof}
Fix an outcome of $X$. For a vertex $z$ let $k_z=|N(z)\cap X|$, and let $\hat k_z=k_z$ if $k_z\ge s/\sqrt r$ and $\hat k_z=0$ otherwise; so $\hat k_z=0$ exactly for the small cuts. As $ps\ge\eps^2$, $p\mu\ge\eps^2/2$ and $\lambda=r\mu\ge rdp/2$, Lemma~\ref{lem:parameters} gives
\begin{equation}\label{eq:line-bounds}
 \frac ms+\frac m\lambda+\frac d{\lambda s}=O\Bigl(\frac1{r\eps^2}\Bigr).
\end{equation}

As $\sum_zk_z(k_z-1)=\sum_{x\ne y\in X}|N(x)\cap N(y)|$ and $\sum_zk_z=ds$, we have $\lambda e(X)\le\sum_zk_z(k_z-1)$ and $\sum_zk_z^2\le ds+\lambda s^2$. By~\eqref{eq:stuck}, the small cuts contribute at most $\lambda s^2/200$ to the first sum, so
\[
 \lambda e(X)-\frac{\lambda s^2}{200}\le\|\hat k\|^2\le ds+\lambda s^2\le2\lambda s^2,
\]
as $d\le\lambda s$ by~\eqref{eq:line-bounds}. Moreover $\one_X^{\mathsf T}A\hat k=\sum_z\hat k_zk_z=\|\hat k\|^2$. As $-m$ is the least eigenvalue of $A$, the vector $v=\hat k-\lambda\one_X$ satisfies $v^{\mathsf T}Av\ge-m\|v\|^2$, and $\|v\|^2\le\|\hat k\|^2+\lambda^2s\le2\lambda s^2+\lambda^2s$. Expanding $v^{\mathsf T}Av$ and using~\eqref{eq:line-bounds} gives
\begin{align*}
 \hat k^{\mathsf T}A\hat k&\ge2\lambda\|\hat k\|^2-\lambda^2e(X)-m\|v\|^2\ge\lambda^2e(X)-\lambda^2s^2\Bigl(\frac1{100}+\frac{2m}\lambda+\frac ms\Bigr)\\
 &\ge\lambda^2e(X)-\lambda^2s^2\Bigl(\frac1{100}+O\Bigl(\frac1{r\eps^2}\Bigr)\Bigr).
\end{align*}
The left-hand side counts the walks $x,z,w,y$ with $x,y\in X$ and $\hat k_z,\hat k_w>0$. We discard the walks in which $x$ and $w$ are not adjacent: given $w$ and $y$, there are at most $\mu s+d$ choices of $(x,z)$, as $x\ne w$ leaves at most $\mu$ choices of $z$, and $x=w$ at most $d$. As $\sum_w\hat k_w\le(\sqrt r/s)\|\hat k\|^2\le2\lambda s\sqrt r$, these walks number at most $2\lambda s\sqrt r(\mu s+d)=O(\lambda^2s^2/(\eps^2\sqrt r))$, as $\mu=\lambda/r$ and $d=O(\lambda s/(r\eps^2))$. By symmetry, the same bound holds for the walks in which $z$ and $y$ are not adjacent. Among the remaining walks, those with non-adjacent $x\ne y$ have $z,w\in N(x)\cap N(y)$, so they number at most $s^2\mu^2=\lambda^2s^2/r^2$; and those with $x=y$ number at most $sd\lambda=O(\lambda^2s^2/(r\eps^2))$. Every other walk has adjacent $x,y$ and gives an ordered edge $(z,w)$ of $\Lambda_{xy}$. Hence, as $r$ is large,
\[
 \sum_{(x,y)}\bigl(\lambda^2-e(\Lambda_{xy})\bigr)\le\lambda^2s^2\Bigl(\frac1{100}+O\Bigl(\frac1{\eps^2\sqrt r}\Bigr)\Bigr)\le\frac{\lambda^2s^2}{50},
\]
where the sum is over the ordered edges of $X$. Every term is nonnegative, so fewer than $12s^2/50<s^2/4$ ordered edges of $X$ are not rich. As $e(X)\ge s^2/2$, at least $s^2/4$ ordered edges of $X$ are rich, on every outcome. So
\[
 \frac14\le\E\Bigl[\frac{|\{\text{rich ordered edges in }X\}|}{s^2}\Bigr]=\sum_{(x,y)\text{ rich}}\E\Bigl[\frac{\one[x,y\in X]}{s^2}\Bigr]\le\frac Kp\cdot\frac{|\{\text{rich ordered edges}\}|}{n^2},
\]
which gives at least $nd/(4K)$ rich ordered edges.

Let $\mathcal L$ be the set of lines that contain a rich ordered edge. By Lemma~\ref{lem:line-basics}, every rich ordered edge lies on exactly one line of $\mathcal L$, and every line contains at most $(\lambda+2)(\lambda+1)\le2\lambda^2$ ordered edges; so $|\mathcal L|\ge nd/(8K\lambda^2)$. Let $\ell_1,\ell_2$ be independent uniformly random lines of $\mathcal L$. By the Cauchy--Schwarz inequality, $\E|\ell_1\cap\ell_2|=\sum_v\Pr(v\in\ell_1)^2\ge(\E|\ell_1|)^2/n\ge9\lambda^2/(16n)$. On the other hand, $|\ell_1\cap\ell_2|\le1$ unless $\ell_1=\ell_2$, which has probability $1/|\mathcal L|$; so $\E|\ell_1\cap\ell_2|\le1+2\lambda/|\mathcal L|\le1+16K\lambda^3/(nd)\le1+\lambda^2/(32n)$, as $\lambda/d=O(1/r)$, $K=O(1)$ and $r$ is large. Hence $\lambda^2\le4n$.

So $r^2\mu^2=\lambda^2\le4n$, and $dp\le2\mu$ gives $p^2\mu r^2\le8$, and then $dp^3\le2p^2\mu=O(r^{-2})\le\eps^2$. So $h\le3$, and $h\ge3$ was shown at the start of Section~\ref{sec:reduction}.
\end{proof}

\subsection{Cutting a line}\label{sec:cuts}

In case~\ref{it:red-stuck} of Lemma~\ref{lem:reduction}, let $\mathcal L$ be the set of lines that contain a rich ordered edge, as in the proof of Lemma~\ref{lem:lines}. A uniformly random ordered edge on a line of $\mathcal L$ makes its line $\ell$ visible. A line has at most $\lambda+2$ vertices, which is less than $r$ times the size that we need. We cut it down with the neighbourhood of a vertex $z$ outside $\ell$, and if the cut is too large, with the neighbourhoods of two such vertices. Let
\[
 \alpha=\min\{1,p\mu\};\qquad\text{then}\qquad\alpha\ge\frac{\eps^2}2\qquad\text{and}\qquad\frac{p\mu}r=O(c\alpha^2) .
\]
The first bound was shown at the start of Section~\ref{sec:reduction}. For the second, recall that $h=3$ and $p^2\mu r^2\le8$ by Lemma~\ref{lem:lines}, and $pr^3\ge1/(4c)$ by Lemma~\ref{lem:two-marks}. If $p\mu\ge1$, these give $p\mu\le8/(pr^2)\le32cr$. If $p\mu<1$, then $\alpha=p\mu$, and $p\mu/r\le c\alpha^2$ as $crp\mu\ge cr\eps^2/2\ge1$, since $r$ is large.

\begin{lemma}[Cut lemma]\label{lem:cuts}
In case~\ref{it:red-stuck} of Lemma~\ref{lem:reduction}, there is a good random tuple.
\end{lemma}

\begin{proof}
Let $K=O(1)$ be as in Lemma~\ref{lem:reduction}\ref{it:red-stuck}, and let $E_{\mathcal L}$ be the set of ordered edges on lines of $\mathcal L$; it has at least $nd/(4K)$ elements by Lemma~\ref{lem:lines}. We draw a uniformly random element $(x_0,y_0)$ of $E_{\mathcal L}$, and let $\ell$ be the line through $x_0$ and $y_0$. By Lemma~\ref{lem:line-basics}, distinct lines share no edge, so $\ell$ is a given line with probability $|\ell|(|\ell|-1)/|E_{\mathcal L}|\le4K|\ell|(|\ell|-1)/(nd)$; and $\ell$ is visible after individualising $x_0$ and $y_0$.

For a vertex $z\notin\ell$, let $Y_z=\ell\cap N(z)$ and $\tau_z=|Y_z|$. As $\ell$ is a maximal clique, $z$ has a non-neighbour $v\in\ell$, and $Y_z\subseteq N(z)\cap N(v)$; so $\tau_z\le\mu$. The vertices of $\ell$ have $|\ell|(d-|\ell|+1)$ neighbours outside $\ell$ in total, counted with multiplicity, and $|\ell|\le\lambda+2\le d/2$; so the mean $\bar\tau$ of $\tau_z$ over all $z\notin\ell$ satisfies $\bar\tau\ge|\ell|d/(2n)\ge3p\lambda/8\ge3\alpha r/8$, as $p\lambda=rp\mu\ge r\alpha$.

A \emph{cut} of $\ell$ is drawn as follows: choose two distinct marks uniformly in $\ell$, and then a uniformly random common neighbour $z$ of the marks outside $\ell$, and individualise $z$. Every two vertices of $\ell$ have the same number $\lambda-|\ell|+2$ of common neighbours outside $\ell$, and it is positive, as $\bar\tau>1$. So given $\ell$, the vertex $z$ is drawn with probability proportional to $\tau_z(\tau_z-1)$, and given $\ell$ and $z$, the marks are uniform in $Y=Y_z$; that is, $(z,Y)$ is drawn from the marked law of the random set $Y_z$ for a uniformly random vertex $z\notin\ell$. Let $\tau=|Y|\ge2$. Then for distinct $x,y\in\ell$,
\begin{equation}\label{eq:cut}
 \E\Bigl[\frac{\one[x\in Y]}\tau\Bigm|\ell\Bigr]=\frac1{|\ell|},\qquad\E\Bigl[\frac{\one[x,y\in Y]}{\tau(\tau-1)}\Bigm|\ell\Bigr]=\frac1{|\ell|(|\ell|-1)},
\end{equation}
as both sides are the probabilities that the first mark is $x$, and that the marks are $(x,y)$. By Lemma~\ref{lem:marks} and as $\E[\tau_z^2]\ge\bar\tau^2$ for a uniformly random $z\notin\ell$, we have $\Pr(\tau<t\mid\ell)\le t/(\bar\tau-1)\le4t/(\alpha r)$ for every $t>0$, as $\alpha r\ge\eps^2r/2\ge8$. By~\eqref{eq:cut}, $\E[n^2\one[x,y\in Y]/\tau^2]$ is at most $n^2$ times the expectation of $\one[x,y\in\ell]/(|\ell|(|\ell|-1))$, which is at most $4K/(nd)$ if $x$ and $y$ lie on a common line of $\mathcal L$ and $0$ otherwise. So $Y$ is $4K$-spread.

First suppose that $p\tau<\alpha c^{1/4}$ with probability at least $1/4$. As $\tau<\alpha r/64$ has probability at most $1/16$, the event $\{p\tau<\alpha c^{1/4},\ \tau\ge\alpha r/64\}$ has probability at least $1/8$, and we condition on it. This gives a $32K$-spread set $Y$, drawn together with a random tuple of $3$ entries, and the set lemma applies with $a=\alpha/64$, as $p\tau<\alpha c^{1/4}=64c^{1/4}a\le a/(32CK)$, since $c$ is small; it gives $Q=O(1/\alpha)\le\eps^{-3}$.

Otherwise $p\tau\ge\alpha c^{1/4}$ with probability more than $3/4$. Given $\ell$, we draw two independent cuts $(z_1,Y_1)$ and $(z_2,Y_2)$, with sizes $\tau_1$ and $\tau_2$, and individualise $x_0,y_0,z_1,z_2$. Let $X=Y_1\cap Y_2$ and $\Delta=\tau_1\tau_2/|\ell|$ if $p\tau_1\ge\alpha c^{1/4}$ and $p\tau_2\ge\alpha c^{1/4}$, and $X=\emptyset$ and $\Delta=1$ otherwise. By~\eqref{eq:cut}, for $j\in\{1,2\}$ and distinct $x,y\in\ell$,
\[
 \E\Bigl[\frac{|Y_1\cap Y_2|\,|\ell|}{\tau_1\tau_2}\Bigm|\ell,Y_j\Bigr]=1,\qquad\E\Bigl[\frac{\one[x,y\in Y_1\cap Y_2]\,|\ell|^2}{\tau_1^2\tau_2^2}\Bigm|\ell\Bigr]\le\frac{|\ell|^2}{|\ell|^2(|\ell|-1)^2}=\frac1{(|\ell|-1)^2}.
\]
By the first identity, the condition on $\tau_j$ removes at most $\Pr(p\tau_j<\alpha c^{1/4})<1/4$ from the mean of $|Y_1\cap Y_2|\,|\ell|/(\tau_1\tau_2)$, so $\E[|X|/\Delta]\ge1/2$. By the second, as $\ell$ is a given line with probability at most $4K|\ell|(|\ell|-1)/(nd)$, we get $\E[n^2\one[x,y\in X]/\Delta^2]\le8KA_{xy}/p$ for all distinct $x,y$. On the outcomes with $X\ne\emptyset$, as $3\lambda/4\le|\ell|\le2\lambda=2r\mu$, $\tau_j\le\mu$ and $p^2\mu r^2\le8$,
\[
 \frac{\alpha^2\sqrt c\,r}{16}\le\frac{\alpha^2\sqrt c}{p^2|\ell|}\le\Delta\le\frac{\mu^2}{|\ell|}\le\frac{2\mu}r .
\]
By the selection lemma with $8K$ in place of $K$ and $a=1/2$, reweighting gives a $128K$-spread set $X$, drawn together with a random tuple of $4$ entries, with $\alpha^2\sqrt c\,r/128\le|X|=O(\mu/r)$; here $\Delta/2\ge8$, as $r$ is large. So $p|X|=O(p\mu/r)=O(c\alpha^2)$, and the set lemma applies with $a=\alpha^2\sqrt c/128$, as $p|X|=O(\sqrt c)\,a\le a/(128CK)$, since $c$ is small. It gives $Q=O(1/(\alpha^2\sqrt c))\le\eps^{-5}$.
\end{proof}

This settles all cases with two marks.

\begin{proposition}\label{prop:two-marks}
If $r\ge r_0$ and $M\ge r^{1/10}$, then there is a good random tuple.
\end{proposition}

\begin{proof}
In case~\ref{it:tm-grow} of Lemma~\ref{lem:two-marks}, Lemma~\ref{lem:growth} gives a good random tuple. In case~\ref{it:tm-dense}, Lemma~\ref{lem:reduction} gives one, or a set as in its case~\ref{it:red-stuck}, and then Lemma~\ref{lem:cuts} gives one.
\end{proof}

\section{One mark: six averaging steps}\label{sec:averaging}

In this section, $r\ge r_0$ and $M<r^{1/10}$, and we find a good random tuple (Lemma~\ref{lem:averaging}). Then we complete the proofs of the upper bounds (Section~\ref{sec:proof}). By~\eqref{eq:h} and~\eqref{eq:M},
\begin{equation}\label{eq:few}
 \eps^2\le np^h=O(r^{1/10}),\qquad pr^h=O\Bigl(\frac{r^{1/10}}{\eps^2}\Bigr) .
\end{equation}
So common neighbourhoods of $h$ random vertices are small, but they favour edges only mildly. To obtain a set with about $r$ elements, we put a random edge into the tuple: its ends have $\lambda$ common neighbours, of which about $\lambda p^{h-2}\approx rnp^h$ survive the other $h-2$ vertices. Such a set, however, contains its neighbourhood structure around a fixed edge, and the labels of two vertices are correlated. We repair this by averaging: we pass from a density $f$ to its neighbour average $Pf$, which spreads the mass, and then intersect with the common neighbourhood of $h-1$ fresh random vertices, which concentrates it again, so that positive values stay large. Each step reduces the pair bound by a factor of $2$, up to an additive constant, and six steps suffice.

\subsection{One mark}\label{sec:one-mark}

\begin{lemma}\label{lem:one-mark}
There are a random tuple $\bar u$ of $h$ entries and a random density $f$, always visible in $\chi_{\bar u}$, such that on every outcome $\max f=O(n/(r\eps^2))$ and $f_x/d=\Omega(r^{9/10})$ whenever $f_x>0$, and such that $\E f_x\le2$ for every vertex $x$.
\end{lemma}

\begin{proof}
Let $(u_1,u_2)$ be a uniformly random ordered edge, let $u_3,\ldots,u_h$ be independent uniformly random vertices, let $S$ be the common neighbourhood of $u_1,\ldots,u_h$, and let $s=|S|$. Given the edge, $s$ has the expectation $\nu=\lambda p^{h-2}$, and by~\eqref{eq:parameters}, $rnp^h/2\le\nu\le rnp^h$. Two distinct vertices have at most $\lambda\le rp^2n$ common neighbours, so given the edge, two distinct vertices of $N(u_1)\cap N(u_2)$ both lie in $S$ with probability at most $(rp^2)^{h-2}$; hence $\E[s^2]\le\nu+\lambda^2(rp^2)^{h-2}=\nu+r^{h-2}\nu^2$.

We weight the outcomes by $s$ and choose a \emph{mark} uniformly in $S$. Every vertex has $d\lambda$ ordered edges in its neighbourhood, so the mark is a uniformly random vertex; given the outcome, it is uniform in $S$. So the density $f=f_S$ satisfies $\E f_x=n\Pr(\text{the mark is }x)=1$ under the weighted law. Under the weighted law, an event $\mathcal E$ has probability $\E[s\one_{\mathcal E}]/\nu$. Hence $\Pr(s<\nu/4)\le1/4$, and $\Pr(s>4(1+r^{h-2}\nu))\le\E[s^2]/(4\nu(1+r^{h-2}\nu))\le1/4$. We condition on $\nu/4\le s\le4(1+r^{h-2}\nu)$; then $\E f_x\le2$.

On every outcome, $\max f=n/s\le4n/\nu\le8n/(r\eps^2)$, by~\eqref{eq:few}. Moreover $pr=O(1/r)\le np^h$, so $prs\le4(pr+pr^{h-1}\nu)\le4np^h(1+pr^h)=O(M)=O(r^{1/10})$ by~\eqref{eq:M}, and the positive values of $f/d$ are $1/(ps)=\Omega(r^{9/10})$.
\end{proof}

\subsection{Averaging}\label{sec:averaging-steps}

An averaging step must keep three properties: the expectation of the density is bounded, its maximum is a bounded multiple of $n/r$, and its positive values are large. The maximum matters because the intersection with fresh neighbourhoods must keep a constant fraction of the mass, which needs a variance bound. This is also why we cap the neighbour average before intersecting: it loses at most half of the mass and bounds the contribution of single vertices.

\begin{lemma}\label{lem:averaging-step}
Let $1\le\kappa\le\eps^{-20}$ and $\varphi\le2r$. Let $f$ be a random density that is always visible in $\chi_{\bar u}$, for a random tuple $\bar u$ of at most $k$ entries, such that on every outcome $\max f\le\kappa n/r$ and $f_x/d\ge\varphi$ whenever $f_x>0$, and such that $\E f_x\le\kappa$ for every vertex $x$. Let $g=Pf$. Then there is a random density $f'$, always visible in $\chi_{\bar u'}$ for a random tuple $\bar u'$ of at most $k+h-1$ entries, such that on every outcome $\max f'=O(\kappa n/(r\eps^2))$ and $f'_x/d=\Omega(\varphi/r^{1/10})$ whenever $f'_x>0$, and such that for all vertices $x\ne y$
\[
 \E f'_x\le8\kappa\qquad\text{and}\qquad\E[f'_xf'_y]\le32\bigl(1+r^{h-1}A_{xy}\bigr)\E[g_xg_y],
\]
where the last expectation refers to $f$.
\end{lemma}

\begin{proof}
On every outcome, let $\hat g=\min\{g,\gamma\}$ with $\gamma=2(r+\max f/d)$. By~\eqref{eq:walks}, $\langle g^2\rangle=f^{\mathsf T}P^2f/n\le\sum_xf_x^2/(nd)+r\le\max f/d+r=\gamma/2$. Hence $\langle g-\hat g\rangle\le\langle g^2\rangle/\gamma\le1/2$, and $1/2\le\langle\hat g\rangle\le1$. As $pr^2=O(1)$ and $\kappa\ge1$, we have $\gamma\le2(r+\kappa/(pr))=O(\kappa/(pr))$.

Let $w_1,\ldots,w_{h-1}$ be independent uniformly random vertices, let $U=N(w_1)\cap\cdots\cap N(w_{h-1})$, and let $\tilde f=\hat g\one_U/p^{h-1}$. Fix $\bar u$ and $f$. Then $\E\langle\tilde f\rangle=\langle\hat g\rangle$. Two distinct vertices both lie in $U$ with probability at most $p^{2(h-1)}$ if they are non-adjacent and at most $(rp^2)^{h-1}$ if they are adjacent, as $\mu\le p^2n$ and $\lambda\le rp^2n$. So the variance of $\langle\tilde f\rangle$ is at most
\[
 \sum_x\frac{\hat g_x^2}{n^2p^{h-1}}+r^{h-1}\frac{\hat g^{\mathsf T}A\hat g}{n^2}\le\frac{\gamma\langle\hat g\rangle}{np^{h-1}}+r^{h-1}\frac{f^{\mathsf T}PAPf}{n^2}=O\Bigl(\frac\kappa{rnp^h}+\kappa pr^{h-1}\Bigr)\le\frac1{32},
\]
where we used $\hat g\le g$, then $f^{\mathsf T}PAPf\le(\lambda/d)\sum_xf_x^2+O(p)(\sum_xf_x)^2=O(\kappa pn^2)$ by~\eqref{eq:walks}, and finally~\eqref{eq:few}, $\kappa\le\eps^{-20}$ and that $r$ is large. By Chebyshev's inequality, the event $\mathcal E=\{1/4\le\langle\tilde f\rangle\le2\}$ has probability at least $1-16/32=1/2$. We condition on $\mathcal E$ and let $f'=\tilde f/\langle\tilde f\rangle$; this is a density that is visible in $\chi_{\bar u'}$ for the concatenation $\bar u'$ of $\bar u$ and $(w_1,\ldots,w_{h-1})$.

On every outcome, $\max f'\le4\gamma/p^{h-1}=O(\kappa n/(r\cdot np^h))=O(\kappa n/(r\eps^2))$. If $f'_x>0$, then $g_x>0$, so $g_x\ge f_w/d\ge\varphi$ for a neighbour $w$ of $x$, and as $\gamma\ge2r\ge\varphi$, also $\hat g_x\ge\varphi$. Hence $f'_x/d\ge\varphi/(2dp^{h-1})=\varphi/(2np^h)=\Omega(\varphi/r^{1/10})$, by~\eqref{eq:few}. As $\mathcal E$ has probability at least $1/2$ for all $\bar u$ and $f$, and $f'\le4\tilde f$ on $\mathcal E$, we get $\E f'_x\le8\E\hat g_x\le8\E g_x\le8\kappa$ and $\E[f'_xf'_y]\le32\E[\hat g_x\hat g_y]\Pr(x,y\in U)/p^{2(h-1)}\le32(1+r^{h-1}A_{xy})\E[g_xg_y]$.
\end{proof}

The pair bound improves from one step to the next because of the factor $pr^{h-1}$, which is small by~\eqref{eq:few}.

\begin{lemma}[Averaging lemma]\label{lem:averaging}
If $M<r^{1/10}$, then there is a good random tuple.
\end{lemma}

\begin{proof}
Let $f_1$ be the density of Lemma~\ref{lem:one-mark}, and for $i=1,\ldots,6$ let $f_{i+1}$ be the density $f'$ that Lemma~\ref{lem:averaging-step} gives for $f=f_i$. By Lemma~\ref{lem:one-mark}, $f_1$ satisfies the hypotheses of Lemma~\ref{lem:averaging-step} with some $2\le\kappa_1\le\eps^{-3}$ and $\varphi_1=\Omega(r^{9/10})$, as $\eps$ is small. If $f_i$ satisfies them with $\kappa_i\le\eps^{-3i}$ and $\varphi_i$, then $f_{i+1}$ satisfies them with some $\kappa_{i+1}=\max\{O(\kappa_i/\eps^2),8\kappa_i\}\le\eps^{-3(i+1)}$ and $\varphi_{i+1}=\Omega(\varphi_i/r^{1/10})$, as $\eps$ is small; and Lemma~\ref{lem:averaging-step} applies to $f_i$ for $i\le6$, as $\kappa_i\le\eps^{-18}$. So the random tuple for $f_7$ has at most $h+6(h-1)=O(1)$ entries, $\kappa_7\le\eps^{-21}$, and the positive values of $f_7/d$ are at least $\varphi_7=\Omega(r^{3/10})$.

Let $g_i=Pf_i$ and let $Q_i$ be the maximum of $\E[(g_i)_x(g_i)_y]$ over all $x\ne y$. As $g_1\le1/p$ and $\E g_1=P\E f_1\le2$, we have $Q_1\le2/p$. We show that
\[
 Q_{i+1}=O(\kappa_{i+1}^2)+O(pr^{h-1})Q_i .
\]
Let $x\ne y$, and write $\E[(g_{i+1})_x(g_{i+1})_y]=\sum_{z,w}P_{xz}P_{yw}\E[(f_{i+1})_z(f_{i+1})_w]$. The terms with $z=w$ contribute at most $\max f_{i+1}\cdot\kappa_{i+1}(P^2)_{xy}\le\kappa_{i+1}^2$, as $(P^2)_{xy}\le r/n$. By Lemma~\ref{lem:averaging-step} and~\eqref{eq:walks}, the terms with $z\ne w$ contribute at most
\[
 32\sum_{z,w}P_{xz}P_{yw}\E[(g_i)_z(g_i)_w]+32r^{h-1}Q_i(PAP)_{xy}\le32\E\bigl[(P^2f_i)_x(P^2f_i)_y\bigr]+O(pr^{h-1})Q_i .
\]
By the Cauchy--Schwarz inequality, $(P^2f_i)_x^2\le n\sum_z(P^2)_{xz}^2(f_i)_z$, so $\E[(P^2f_i)_x^2]\le n\kappa_i(P^4)_{xx}=O(\kappa_i)$, as $(P^4)_{xx}$ is the average of $(P^3)_{zx}=(PAP)_{zx}/d=O(1/n)$ over the neighbours $z$ of $x$. So $\E[(P^2f_i)_x(P^2f_i)_y]=O(\kappa_i)=O(\kappa_{i+1}^2)$.

By~\eqref{eq:few}, $O(pr^{h-1})=O(r^{1/10}/(\eps^2r))\le1/2$, as $r$ is large. So
\[
 Q_7\le O(\kappa_7^2)+O(pr^{h-1})^6\,\frac2p\le O(\eps^{-42})+O\Bigl(\frac{r^{1/2}}{\eps^{10}r}\Bigr)\le\eps^{-43},
\]
as $(pr^{h-1})^6/p=(pr^h)^5r^{h-6}=O(r^{1/2}/\eps^{10})\,r^{-1}$ by~\eqref{eq:few} and $h\le5$, and as $\eps$ is small and $r$ is large. As $\varphi_7=\Omega(r^{3/10})\ge256\eps^{-43}$, since $r$ is large, $f_7$ satisfies the pair criterion with $Q=\eps^{-43}$.
\end{proof}

\subsection{Proof of the upper bounds}\label{sec:proof}

\begin{proof}[Proof of Theorem~\ref{thm:nongeometric}]
If $r<r_0$, then Lemma~\ref{lem:small-r} with $R=r_0$ gives a tuple of $O(\log n)$ vertices, as $r_0$ is a constant. So let $r\ge r_0$. By Proposition~\ref{prop:two-marks} if $M\ge r^{1/10}$, and by Lemma~\ref{lem:averaging} if $M<r^{1/10}$, there is a good random tuple, and so a tuple $\bar v$ of $O(\log n)$ vertices such that $\chi_{\bar v}$ is discrete.
\end{proof}

\begin{proof}[Proof of Theorems~\ref{thm:upper} and~\ref{thm:base}]
Let $G$ be a strongly regular graph of order $n\ge2$. If $G$ is imprimitive, then $\WL{2}$ identifies $G$ (Section~\ref{sec:prelims}); Theorem~\ref{thm:base} does not concern this case. So let $G$ be primitive. The Weisfeiler--Leman dimension, the automorphism group and the colouring computed by colour refinement after individualising a set of vertices do not change under complementation, and neither does the class of exceptions in Theorem~\ref{thm:base}; hence we may assume $d\le(n-1)/2$.

If $\lambda>3m\mu$ and $m=2$, then by Proposition~\ref{prop:lattice}, $G$ is a triangular or square lattice graph, which $\WL{2}$ identifies; Theorem~\ref{thm:base} excludes these graphs and their complements. Otherwise, Proposition~\ref{prop:geometric} if $\lambda>3m\mu$ and $m\ge3$, and Theorem~\ref{thm:nongeometric} if $\lambda\le3m\mu$, give a tuple $\bar v$ of $O(\log n)$ vertices such that $\chi_{\bar v}=\chi^1_{G,\bar v}$ is discrete. By Lemma~\ref{lem:individualisation} with $k=1$, we get $\WLdim(G)\le|\bar v|+1$, and the set $S$ of entries of $\bar v$ is a base of $G$. As an automorphism is determined by the images of the vertices of a base, $|\Aut(G)|\le n^{|S|}$.
\end{proof}

\section{The lower bound}\label{sec:lower}

In this section we prove Theorem~\ref{thm:lower}; it is independent of Sections~\ref{sec:progress}--\ref{sec:averaging}. We need two non-isomorphic strongly regular graphs that $\WL{k}$ cannot tell apart. Latin square graphs reduce this to two non-isomorphic groups whose difference cannot be seen locally (Section~\ref{sec:latin}). Our two groups have the same abelian normal subgroup $M$ with the same quotient, an elementary abelian $2$-group $V$; in one group $M$ has a complement, and in the other it does not, because of a trace identity (Section~\ref{sec:trace}). Over small subspaces of $V$, however, complements exist in both groups, and they can be extended when the subspace grows (Section~\ref{sec:local}). Duplicator uses them as local isomorphisms between the two groups and wins the bijective pebble game (Section~\ref{sec:duplicator}). The extension property rests on symmetric dimension expanders, which we construct in Section~\ref{sec:expanders}.

\subsection{Latin square graphs}\label{sec:latin}

Latin square graphs turn groups into strongly regular graphs, and they keep enough of the group to distinguish non-isomorphic groups. For a finite group $\Gamma$ of order $q$, the \emph{Latin square graph} $\LS(\Gamma)$ has vertex set $\Gamma^2$; we call its vertices \emph{cells}. Two distinct cells $(a,b)$ and $(c,e)$ are adjacent if $a=c$, or $b=e$, or $ab=ce$. Thus the rows, the columns and the entry classes of the multiplication table form three partitions into cliques; in the language of Section~\ref{sec:geometric}, $\LS(\Gamma)$ is the point graph of a net with three parallel classes. We use two well-known facts.
\begin{enumerate}[label=\textup{(L\arabic*)},leftmargin=3em]
 \item\label{L1} $\LS(\Gamma)$ is strongly regular with parameters $(q^2,3(q-1),q,6)$; see~\cite{Bos63,BvM22}.
 \item\label{L2} If $q\ge5$, then $\LS(\Gamma)\cong\LS(\Gamma')$ implies $\Gamma\cong\Gamma'$. Indeed, for $q>4$ the Latin square can be recovered from its graph up to permutations of rows, columns and symbols and of the three roles~\cite[Proposition~2.4]{BCPS22}, and paratopic Cayley tables of groups belong to isomorphic groups~\cite[Theorem~2.5]{BCPS22}, a consequence of Albert's theorem~\cite{Alb43}.
\end{enumerate}

\subsection{Two groups separated by a trace}\label{sec:trace}

We build both groups on the set $V\times V^{16}\times\F^{17}$, where $V$ is a vector space over $\F$. Their multiplications differ in a single term, which changes the square of a lift of a basis vector of $V$. In the first group, $v\mapsto(v,0,0)$ is a complement of the subgroup $M$ of elements with first component zero. In the second group, a complement would give a solution of a system of linear equations, which sums to $0=1$. The multiplication involves sixteen symmetric matrices; their expansion property plays no role in this subsection, but it is what makes the system solvable on small subspaces in Section~\ref{sec:local}.

Let $V$ be the space of column vectors of some length $\dim V\ge2$ over $\F$, and fix symmetric matrices $T_1,\ldots,T_{16}\in\F^{\dim V\times\dim V}$ with the \emph{expansion property}
\begin{equation}\label{eq:expansion}
 \dim\Bigl(P+\sum_{i=1}^{16}T_iP\Bigr)\ge\frac32\dim P\qquad\text{for all subspaces $P\le V$ with $0<\dim P\le\frac{\dim V}2$}.
\end{equation}
Such matrices exist by Lemma~\ref{lem:expanders} in Section~\ref{sec:expanders}. We number the coordinates of $\F^{17}$ from $0$ to $16$, and $e_0$ is the first unit vector. For $u=(u_1,\ldots,u_{16})\in V^{16}$ and $w\in V$ put
\[
 \omega(u,w)=\Bigl(\sum_{i=1}^{16}u_i^{\mathsf T}T_iw,\ u_1^{\mathsf T}w,\ \ldots,\ u_{16}^{\mathsf T}w\Bigr)\in\F^{17}.
\]
For $\eps\in\{0,1\}$ let $\Gamma_\eps$ be the set $V\times V^{16}\times\F^{17}$ with the multiplication
\begin{equation}\label{eq:group}
 (v,u,z)\cdot(v',u',z')=\bigl(v+v',\ u+u',\ z+z'+\omega(u,v')+\eps\,v_1v'_1e_0\bigr),
\end{equation}
where $v_1$ denotes the first coordinate of $v$. For $g=(v,u,z)$ we write $\bar g=v$, and we let $M=\{g:\bar g=0\}$.

\begin{lemma}\label{lem:groups}
$\Gamma_\eps$ is a group of order $2^{17(\dim V+1)}$ and nilpotency class two, $g\mapsto\bar g$ is a homomorphism onto $V$, and its kernel $M$ is abelian.
\end{lemma}

\begin{proof}
The correction term $\omega(u,v')+\eps v_1v_1'e_0$ is a bilinear function of the pairs $(v,u)$ and $(v',u')$. Hence~\eqref{eq:group} defines a central extension of the elementary abelian group $V\times V^{16}$ by $\F^{17}$; associativity follows from bilinearity. The order is $2^{\dim V+16\dim V+17}$, and $g\mapsto\bar g$ is a homomorphism by~\eqref{eq:group}. Every commutator lies in the central subgroup $\{(0,0,z)\}$, and the commutator of $(0,u,0)$ and $(w,0,0)$ has the coordinate $u_1^{\mathsf T}w$; so $\Gamma_\eps$ is not abelian and has nilpotency class two. Finally, $\omega(u,0)=0$, so $(0,u,z)\cdot(0,u',z')=(0,u+u',z+z')$, and $M$ is abelian.
\end{proof}

A \emph{complement} of $M$ is a subgroup that meets $M$ trivially and generates $\Gamma_\eps$ together with $M$. Equivalently, it is the image of a \emph{section}, a homomorphism $\sigma:V\to\Gamma_\eps$ with $\overline{\sigma(v)}=v$ for all $v$. Every section has the form $\sigma(v)=(v,F(v),z(v))$, where $F=(F_1,\ldots,F_{16})$ consists of linear maps $V\to V$, by~\eqref{eq:group}; we call $F$ the \emph{middle part} of $\sigma$, and we view the maps $F_i$ as matrices.

\begin{proposition}\label{prop:nonisomorphic}
The groups $\Gamma_0$ and $\Gamma_1$ are not isomorphic.
\end{proposition}

\begin{proof}
In $\Gamma_0$, the map $v\mapsto(v,0,0)$ is a section. Suppose that $\sigma$ is a section of $\Gamma_1$ with middle part $F$. As $V$ is elementary abelian, every element $\sigma(v)$ squares to the identity, and by~\eqref{eq:group}, $\sigma(v)^2=(0,0,\omega(F(v),v)+v_1e_0)$. As the matrices $T_i$ are symmetric, this gives
\begin{equation}\label{eq:squares}
 v^{\mathsf T}F_iv=0\quad(1\le i\le16)\qquad\text{and}\qquad\sum_{i=1}^{16}v^{\mathsf T}T_iF_iv=v_1\qquad\text{for all }v\in V .
\end{equation}
Over $\F$, the first equations say that each $F_i$ is symmetric with zero diagonal; substitute unit vectors and their pairwise sums. Summing the last equation over the standard basis of $V$ gives $\sum_i\tr(T_iF_i)=1$. But $\tr(T_iF_i)=\sum_{j,l}(T_i)_{jl}(F_i)_{lj}=0$, as the diagonal terms vanish and the other terms occur in equal pairs. Hence $M$ has no complement in $\Gamma_1$.

It remains to show that an isomorphism $\Gamma_0\to\Gamma_1$ would map $M$ to $M$, and hence a complement of $M$ to a complement of $M$. We show that $M$ is the only abelian subgroup of order $|M|$ in $\Gamma_\eps$. Let $\Gamma'$ be an abelian subgroup, and let $t$ be the dimension of $\{\bar g:g\in\Gamma'\}$. The commutator of elements $(0,u,z)$ and $(w,u',z')$ is $(0,0,\omega(u,w))$, so for every $(0,u,z)\in\Gamma'$, the vectors $u_1,\ldots,u_{16}$ are orthogonal to all $\bar g$ with $g\in\Gamma'$. Hence $|\Gamma'|\le2^t\cdot2^{16(\dim V-t)}\cdot2^{17}=2^{-15t}|M|$. So if $|\Gamma'|\ge|M|$, then $t=0$, that is, $\Gamma'\le M$, and $\Gamma'=M$.
\end{proof}

\subsection{Local sections}\label{sec:local}

Duplicator does not need a section over all of $V$, only over the small subspaces spanned by the pebbled cells. In this subsection we show that sections over small subspaces exist, and that they can be extended to every slightly larger subspace. For a subspace $P\le V$, let $\Gamma_\eps(P)=\{g\in\Gamma_\eps:\bar g\in P\}$. A \emph{section over} $P$ is a homomorphism $\sigma:P\to\Gamma_1$ with $\overline{\sigma(v)}=v$ for all $v\in P$. As before, $\sigma(v)=(v,F(v),z(v))$, where now $F=(F_1,\ldots,F_{16})$ with $F_i\in\Hom(P,V)$, the \emph{middle part} of $\sigma$. A section over $P$ yields an isomorphism between $\Gamma_0(P)$ and $\Gamma_1(P)$, and whether a tuple $F$ is the middle part of a section is decided by the squares~\eqref{eq:squares}.

\begin{lemma}\label{lem:sections}
Let $P\le V$.
\begin{enumerate}[(a)]
 \item\label{it:sec-iso} A section $\sigma$ over $P$ with middle part $F$ defines a group isomorphism
 \[
  \Phi_\sigma:\Gamma_0(P)\to\Gamma_1(P),\qquad(v,u,z)\mapsto(v,u+F(v),z+z(v)),
 \]
 with $\overline{\Phi_\sigma(g)}=\bar g$ for all $g$.
 \item\label{it:sec-extend} Let $P\le P'\le V$, and let $F'\in\Hom(P',V)^{16}$ satisfy~\eqref{eq:squares} for all $v\in P'$. Then every section over $P$ whose middle part is the restriction of $F'$ to $P$ extends to a section over $P'$ with middle part $F'$.
\end{enumerate}
\end{lemma}

\begin{proof}
(a) In $\Gamma_1$, we have $\Phi_\sigma(v,u,z)=\sigma(v)\cdot(0,u,z)$, and in $\Gamma_0$, we have $(v,u,z)=(v,0,0)\cdot(0,u,z)$, where $v\mapsto(v,0,0)$ is a homomorphism. As $(0,u,z)\mapsto(0,u,z)$ is an isomorphism between the copies of $M$ in $\Gamma_0$ and $\Gamma_1$, and by~\eqref{eq:group} conjugation by $(v,0,0)$ in $\Gamma_0$ and by $\sigma(v)$ in $\Gamma_1$ act on $M$ in the same way, namely by $(0,u,z)\mapsto(0,u,z+\omega(u,v))$, the map $\Phi_\sigma$ preserves products. It is bijective, as it is a translation on every fibre of $g\mapsto\bar g$.

(b) For $v,w\in P'$ put $\omega_{F'}(v,w)=\omega(F'(v),w)+v_1w_1e_0$. This is bilinear, and it vanishes for $v=w$ by~\eqref{eq:squares}, so it is alternating. By~\eqref{eq:group}, elements $g=(v,F'(v),z)$ and $g'=(w,F'(w),z')$ of $\Gamma_1$ satisfy $g^2=(0,0,\omega_{F'}(v,v))=1$, and their commutator is $(0,0,\omega_{F'}(v,w)+\omega_{F'}(w,v))=1$. Now take a basis of $P'$ that extends a basis of $P$, map the old basis vectors to their values under the given section, and the new basis vectors $v$ to $(v,F'(v),0)$. These images are commuting involutions, so this assignment extends to a homomorphism $P'\to\Gamma_1$, which is a section over $P'$ extending the given one. Its middle part is linear and agrees with $F'$ on the basis, as middle components add under~\eqref{eq:group}; so it is $F'$.
\end{proof}

In particular, applied to $P=0$, Lemma~\ref{lem:sections}\ref{it:sec-extend} shows that every $F'$ that satisfies~\eqref{eq:squares} on $P'$ is the middle part of a section over $P'$. It remains to find tuples that satisfy~\eqref{eq:squares} on small subspaces and that can always be extended. A natural attempt is to solve~\eqref{eq:squares} step by step, but an early choice may be inconsistent with the trace identity that later steps must respect. We therefore impose, in advance, all linear consequences of~\eqref{eq:squares} that do not lead to a contradiction. To find them, consider what a global solution $F$ of~\eqref{eq:squares} would satisfy. The matrices $vv^{\mathsf T}$ span the symmetric matrices, so the last equation gives $\sum_i\tr(F_iXT_i)=X_{11}$ for every symmetric $X$, by linearity. The first equations make $F_i$ alternating, so $\tr(F_iY)=0$ for every symmetric $Y$. Adding these traces for $Y=D_i+XT_i$ yields $\sum_i\tr(F_iD_i)=X_{11}$ whenever all $D_i+XT_i$ are symmetric. We keep these equations, but only for matrices $X$ of small rank and for $D_i$ with image in the subspace in question.

\begin{definition}\label{def:witness}
Let $P\le V$. A \emph{witness on $P$} is a pair $(D,X)$, where $D=(D_1,\ldots,D_{16})$ with $D_i\in\F^{\dim V\times\dim V}$ and $\im D_i\subseteq P$, and $X\in\F^{\dim V\times\dim V}$ is symmetric, such that
\[
 \rk X\le\frac{\dim V}2\qquad\text{and}\qquad D_i+XT_i\text{ is symmetric for all }i .
\]
A tuple $F\in\Hom(P,V)^{16}$ is \emph{consistent} on $P$ if
\begin{equation}\label{eq:test}
 \sum_{i=1}^{16}\tr(F_iD_i)=X_{11}\qquad\text{for every witness $(D,X)$ on $P$}.
\end{equation}
\end{definition}

Here $F_iD_i$ is a map $V\to P\to V$, so its trace is defined. Every witness on $P$ is a witness on every subspace containing $P$; hence the restriction of a consistent tuple to a subspace is consistent. The rank bound excludes the pair $(0,I)$, which would turn~\eqref{eq:test} into the contradiction $0=1$ of Proposition~\ref{prop:nonisomorphic}.

\begin{lemma}\label{lem:consistent}
Every consistent tuple on $P$ satisfies~\eqref{eq:squares} for all $v\in P$.
\end{lemma}

\begin{proof}
Let $v\in P$. The pair with $X=0$, $D_j=vv^{\mathsf T}$ and $D_i=0$ for $i\ne j$ is a witness, and~\eqref{eq:test} gives $v^{\mathsf T}F_jv=0$. The pair with $X=vv^{\mathsf T}$ and $D_i=vv^{\mathsf T}T_i$ for all $i$ is a witness, as $D_i+XT_i=0$, and~\eqref{eq:test} gives $\sum_iv^{\mathsf T}T_iF_iv=v_1^2=v_1$.
\end{proof}

Why can a consistent tuple be extended? Its defining equations~\eqref{eq:test} form a linear system, and a linear system can be extended unless the new equations, combined, contradict the old ones. This can happen only if the witnesses fail to form a vector space, that is, if the sum of two witnesses violates the rank bound. The expansion property excludes this on small subspaces.

\begin{lemma}\label{lem:rank}
Every witness $(D,X)$ on a subspace $P$ satisfies $\rk X\le34\dim P$.
\end{lemma}

\begin{proof}
Transposing the symmetric matrix $D_i+XT_i$ gives $T_iX=XT_i+D_i+D_i^{\mathsf T}$, so
\[
 \im X+\sum_iT_i\im X\subseteq\im X+P+\sum_i\im D_i^{\mathsf T}.
\]
Each $D_i^{\mathsf T}$ has rank at most $\dim P$. If $X\ne0$, then $0<\rk X\le\dim V/2$, and~\eqref{eq:expansion} gives $\frac12\rk X\le17\dim P$.
\end{proof}

\begin{lemma}\label{lem:extension}
Let $P\le P'\le V$ with $\dim P'\le\dim V/136$. Every consistent tuple on $P$ extends to a consistent tuple on $P'$.
\end{lemma}

\begin{proof}
We first show that the witnesses on $P'$ form a vector space, and that $D$ determines $X$. The conditions in the definition of a witness are linear, except for the rank bound. By Lemma~\ref{lem:rank}, the sum of two witnesses on $P'$ satisfies $\rk X\le68\dim P'\le\dim V/2$, so it is a witness. If $(D,X)$ and $(D,X')$ are witnesses, then $(0,X+X')$ is a witness on the zero subspace, and Lemma~\ref{lem:rank} gives $X=X'$.

Let $\eset(P)=\Hom(V,P)^{16}$ be the space of all tuples $D$ with $\im D_i\subseteq P$ for all $i$, and let $\dset(P)\le\eset(P)$ consist of those $D$ that admit a witness $(D,X)$ on $P$. By the first part, $D\mapsto X_{11}$ is a well-defined linear functional on $\dset(P')$. The only condition in the definition of a witness that involves the subspace is $\im D_i\subseteq P$; hence
\[
 \dset(P')\cap\eset(P)=\dset(P).
\]
Now let $F$ be consistent on $P$. The functional $D\mapsto\sum_i\tr(F_iD_i)$ on $\eset(P)$ and the functional $D\mapsto X_{11}$ on $\dset(P')$ agree on $\dset(P')\cap\eset(P)=\dset(P)$, by consistency. Hence they have a common linear extension to $\eset(P')$. The trace pairing between $\Hom(V,P')$ and $\Hom(P',V)$ is non-degenerate, so this extension has the form $D\mapsto\sum_i\tr(F'_iD_i)$ for a tuple $F'\in\Hom(P',V)^{16}$. Its agreement with the first functional on $\eset(P)$ means that $F'$ restricts to $F$, and its agreement with the second on $\dset(P')$ means that $F'$ is consistent on $P'$.
\end{proof}

\subsection{Duplicator's strategy}\label{sec:duplicator}

We now put the pieces together. The pebbled cells of $\LS(\Gamma_0)$ span a small subspace $P$ of $V$, and Duplicator keeps a section $\sigma$ over $P$ whose isomorphism $\Phi_\sigma$ maps the pebbled cells to their partners. To choose a bijection between all cells, she extends $\sigma$ separately for every pair of projections that a new cell may have.

\begin{proof}[Proof of Theorem~\ref{thm:lower}]
Let $k\ge1$, let $\dim V=272(k+1)$, and let $q=2^{17(\dim V+1)}=2^{4624(k+1)+17}$. Let $G_\eps=\LS(\Gamma_\eps)$. By Lemma~\ref{lem:groups} and~\ref{L1}, both graphs are strongly regular with parameters $(q^2,3(q-1),q,6)$, and by Proposition~\ref{prop:nonisomorphic} and~\ref{L2} they are not isomorphic. By Theorem~\ref{thm:cfi}, it suffices to give Duplicator a winning strategy in the bijective $(k+1)$-pebble game on $G_0$ and $G_1$. In each round, Spoiler picks up a pair of pebbles, Duplicator chooses a bijection $f:V(G_0)\to V(G_1)$ that agrees with the pebble pairs on the board, and Spoiler places the pair on a cell $x$ and $f(x)$. Spoiler wins if the pebbled cells do not induce a partial isomorphism.

Duplicator maintains the following invariant whenever Spoiler has just picked up a pair, so that at most $k$ pairs are on the board. Let $P\le V$ be the subspace spanned by $\bar a$ and $\bar b$ for all pebbled cells $(a,b)$ of $G_0$; thus $\dim P\le2k$. The invariant states that there are a consistent tuple $F$ on $P$ and a section $\sigma$ over $P$ with middle part $F$ such that $\Phi_\sigma$ maps both coordinates of every pebbled cell of $G_0$ to the corresponding coordinates of its partner in $G_1$. Initially $P=0$, and the invariant holds trivially.

For $v,w\in V$, the \emph{block} $(v,w)$ of $G_\eps$ consists of the cells $(a,b)$ with $\bar a=v$ and $\bar b=w$. Let $P_{vw}=P+\langle v,w\rangle$, a subspace of dimension at most $2k+2=\dim V/136$. By Lemma~\ref{lem:extension}, $F$ extends to a consistent tuple $F_{vw}$ on $P_{vw}$, and by Lemmas~\ref{lem:consistent} and~\ref{lem:sections}\ref{it:sec-extend}, $\sigma$ extends to a section $\sigma_{vw}$ over $P_{vw}$ with middle part $F_{vw}$. On the block $(v,w)$, Duplicator's bijection is $(a,b)\mapsto(\Phi_{\sigma_{vw}}(a),\Phi_{\sigma_{vw}}(b))$. As $\Phi_{\sigma_{vw}}$ preserves $g\mapsto\bar g$, it maps the block $(v,w)$ of $G_0$ bijectively onto the block $(v,w)$ of $G_1$; hence these maps combine to a bijection $f$. It agrees with the pebble pairs on the board, as $\Phi_{\sigma_{vw}}$ extends $\Phi_\sigma$.

Suppose that Spoiler places the pebbles on a cell in the block $(v,w)$ and its image. Then all pebbled cells of $G_0$ have both coordinates in $\Gamma_0(P_{vw})$, and the map between the pebbled cells is induced by the isomorphism $\Phi=\Phi_{\sigma_{vw}}$ of Lemma~\ref{lem:sections}\ref{it:sec-iso}. As $\Phi$ is injective and preserves products, it preserves the relations $a=c$, $b=e$ and $ab=ce$ between pebbled cells $(a,b)$ and $(c,e)$, and their negations; so the pebbled cells induce a partial isomorphism. When Spoiler next picks up a pair, the remaining pebbled cells span a subspace of $P_{vw}$, and the restrictions of $F_{vw}$ and $\sigma_{vw}$ to it restore the invariant.

Thus Duplicator wins, and $\WL{k}$ does not distinguish $G_0$ and $G_1$. Their order is $n=q^2=2^{9248(k+1)+34}$, so $\WLdim(G_\eps)\ge k+1=(\log_2n-34)/9248$.
\end{proof}

\subsection{Symmetric dimension expanders}\label{sec:expanders}

It remains to construct the matrices with the expansion property~\eqref{eq:expansion}. Families of linear maps with this property are called dimension expanders~\cite{LZ08,DS11}, and independent uniformly random linear maps are dimension expanders by a counting argument~\cite{FG15,JR26}. We need symmetric matrices, and the same count works for them.

\begin{lemma}\label{lem:expanders}
Let $V$ be the space of column vectors of some length $\dim V\ge2$ over $\F$. Then there are symmetric matrices $T_1,\ldots,T_{16}\in\F^{\dim V\times\dim V}$ with the expansion property~\eqref{eq:expansion}.
\end{lemma}

\begin{proof}
We show that independent uniformly random symmetric matrices $T_1,\ldots,T_{16}$ have the expansion property with positive probability. If~\eqref{eq:expansion} fails for a subspace $P$ of dimension $t$, where $1\le t\le\dim V/2$, then $P+\sum_iT_iP$ is contained in a subspace $P'\supseteq P$ of dimension $\lfloor3t/2\rfloor$, so that $T_iP\subseteq P'$ for all $i$. Fix such subspaces $P\le P'$. For a single matrix $T$, the condition $TP\subseteq P'$ says that the bilinear form $(y,x)\mapsto y^{\mathsf T}Tx$ vanishes on $P'^\perp\times P$. Choose a basis of $P\cap P'^\perp$, extend it separately to bases of $P$ and of $P'^\perp$, and extend the union to a basis of $V$. In this basis, the matrix of the form is still a uniformly random symmetric matrix, as a change of basis is a bijection on symmetric matrices. The condition prescribes $t(\dim V-\lfloor3t/2\rfloor)\ge t\dim V/4$ entries, and each independent entry of the upper triangle is prescribed at most twice. So all sixteen matrices map $P$ into $P'$ with probability at most $2^{-16t\dim V/8}=2^{-2t\dim V}$.

A pair $P\le P'$ is determined by a sequence of $\lfloor3t/2\rfloor$ vectors, the first $t$ of which span $P$, so there are at most $2^{3t\dim V/2}$ such pairs. By the union bound, the expansion property fails with probability at most $\sum_{t\ge1}2^{-t\dim V/2}<1$.
\end{proof}

\section{Concluding remarks}\label{sec:conclusion}

We have shown that the Weisfeiler--Leman dimension of strongly regular graphs of order $n$ is $\Theta(\log n)$. The lower bound is attained by Latin square graphs, which are geometric; for them the upper bound comes from Section~\ref{sec:geometric}. For the other primitive strongly regular graphs the upper bound is obtained by individualising the random vertices from which common neighbourhoods are built.

The constants in our bounds are far from optimal. For the geometric graphs, the proof of Proposition~\ref{prop:geometric} gives a moderate constant, but for the other graphs our constant in Theorem~\ref{thm:nongeometric} is astronomically large, as the constants $c$, $\eps$ and $r_0$ of Section~\ref{sec:parameters} form a steep hierarchy. A more conceptual question is whether the methods extend to other classes of highly regular structures, such as primitive coherent configurations of bounded rank or distance-regular graphs of bounded diameter, whose automorphism groups have been studied, for instance, in~\cite{SW15,Wil16}.


\end{document}